\documentclass[11pt,reqno]{amsart}

\usepackage[a4paper,margin=25mm]{geometry}
\usepackage{amsmath,amssymb,amsthm,mathtools}
\usepackage{microtype}
\usepackage{booktabs}
\usepackage{graphicx}
\usepackage[colorlinks=true,linkcolor=blue,citecolor=blue,urlcolor=blue]{hyperref}

\numberwithin{equation}{section}

\theoremstyle{plain}
\newtheorem{theorem}{Theorem}[section]
\newtheorem{lemma}[theorem]{Lemma}
\newtheorem{proposition}[theorem]{Proposition}
\newtheorem{corollary}[theorem]{Corollary}

\theoremstyle{definition}

\newtheorem{assumption}[theorem]{Assumption}

\theoremstyle{remark}
\newtheorem{remark}[theorem]{Remark}

\newcommand{\R}{\mathbb{R}}
\newcommand{\N}{\mathbb{N}}

\newcommand{\cW}{\mathcal{W}}
\newcommand{\cP}{\mathcal{P}}
\newcommand{\cT}{\mathcal{T}}
\DeclarePairedDelimiter{\norm}{\lVert}{\rVert}
\DeclarePairedDelimiter{\abs}{\lvert}{\rvert}
\DeclarePairedDelimiterX{\ip}[2]{\langle}{\rangle}{#1,\, #2}
\DeclarePairedDelimiterX{\ipp}[2]{(}{)}{#1,\, #2}
\newcommand{\jump}[1]{[\![#1]\!]}

\title[Pointwise-in-Time Quasi-Optimality of dG Methods]{Pointwise-in-Time Quasi-Optimality of Discontinuous Galerkin Methods for Time-Fractional Evolution Equations}

\author[T. Wang]{Tao Wang}
\address{School of Information Engineering, Jingdezhen University, Jingdezhen 333000, China}
\email{wangtao5233@hotmail.com, wangtao@jdzu.edu.cn}

\author[B. Li]{Binjie Li}
\address{School of Mathematics, Sichuan University, Chengdu 610064, China}
\email{libinjie@scu.edu.cn}

\author[X. Xie]{Xiaoping Xie}
\address{School of Mathematics, Sichuan University, Chengdu 610064, China}
\email{xpxie@scu.edu.cn}

\thanks{Corresponding author: Binjie Li (\texttt{libinjie@scu.edu.cn}).}


\begin{document}

\begin{abstract}
We study the discontinuous Galerkin method of degree $p\ge0$ in time for fractional evolution equations of order $0<\alpha<1$ in a separable Hilbert space $X$. Under step-size conditions satisfied by uniform, power-graded, and locally perturbed nonuniform grids, we prove that the scalar Ritz projection is quasi-optimal in $L^\infty(0,T)$, with a constant independent of the spectral parameter $\lambda\ge0$. For a positive definite self-adjoint operator $A$ with compact inverse, we apply this result to each eigenmode and obtain an $L^\infty(0,T;X)$ error bound without a logarithmic factor. The proof uses a discrete Green's function, a weighted energy estimate, and a backward dual problem. For the homogeneous problem with $u_0\in D(A^\nu)$, $0<\nu\le1$, the error on the grid $t_j=T(j/J)^\sigma$, $\sigma\ge1$, and its local perturbations is $O(J^{-\min\{\sigma\nu\alpha,p+1\}})$. Numerical experiments illustrate these results for $p=0,1,2,3$.
\end{abstract}

\maketitle

\section{Introduction}\label{sec:intro}
Let $X$ be a separable Hilbert space with inner product $\ipp{\cdot}{\cdot}_X$ and norm $\norm{\cdot}_X$, and let $A : D(A) \subset X \to X$ be a densely defined, self-adjoint, positive definite linear operator with compact inverse $A^{-1}$. A typical example is the negative Laplacian on a bounded domain with homogeneous Dirichlet boundary conditions. Given $0 < T < \infty$, $\alpha \in (0,1)$, $u_0 \in X$, and $f \in L^1(0,T; X)$, we consider the time-fractional evolution equation
\begin{equation}\label{eq:model}
  \big(D_{0+}^\alpha (u - u_0)\big)(t) + A u(t) = f(t), \quad 0 < t \le T, \qquad u(0) = u_0,
\end{equation}
where $D_{0+}^\alpha$ denotes the left-sided Riemann--Liouville fractional derivative of order $\alpha$. The term $D_{0+}^\alpha(u - u_0)$ coincides with the Caputo fractional derivative of $u$ whenever $u$ is sufficiently smooth and satisfies $u(0) = u_0$. For general $u_0 \in X$ and $f \in L^1(0,T; X)$, we interpret \eqref{eq:model} in the mild sense. Writing the derivative in terms of $u-u_0$ allows us to prescribe $u_0$ even when $u$ is not continuous at $t=0$. In the variational analysis of Section~\ref{sec:framework}, we consider weak solutions $u \in {}_0 H^{\alpha/2}(0,T; X) \cap L^2(0,T; D(A^{1/2}))$. Such solutions exist, in particular, when $f \in L^{2/(1+\alpha)}(0,T; X)$.

Even for smooth data, the time derivatives of the solution to \eqref{eq:model} can be unbounded near $t=0$. When $f \equiv 0$ and $u_0 \in D(A^\nu)$ with $0 < \nu \le 1$, the temporal derivatives of $u$ satisfy $\norm{u^{(m)}(t)}_X \le C_{\alpha,m} t^{\nu\alpha - m}\norm{u_0}_{D(A^\nu)}$ for each integer $m \ge 1$ and $0 < t \le T$ \cite{JinLazarovZhou2016SISC,JinZhou2023,LiXie2019,SakamotoYamamoto2011}. On a uniform grid, this singularity can reduce the order of convergence over $[0,T]$ even when the order at a fixed $t>0$ is high. This effect occurs in convolution quadrature \cite{CuestaLubichPalencia2006,JinLazarovZhou2016SISC,Lubich1988,LubichSloanThomee1996} and L1-type finite-difference schemes \cite{JinLazarovZhou2016IMA,YanKhanFord2018}. Discrete maximal regularity of related time-stepping schemes was studied in \cite{JinLiZhou2018}, and energy-norm error estimates on general temporal partitions were established in \cite{LiLuoXie2019SINUM}. For the direct Riemann--Liouville $\mathrm{dG}(0)$ discretization studied below, the pointwise graded-grid analysis in \cite{LiWangXie2020} gives the bound $O(J^{-\min\{\sigma\nu\alpha,1\}})$ on a $J$-step grid with grading exponent $\sigma \ge 1$, including $O(J^{-\nu\alpha})$ on uniform grids.

A common way to improve accuracy near $t=0$ is to start with small time steps and gradually increase them. For finite-difference discretizations such as the L1, $\mathrm{L2\text{-}1_\sigma}$, and L2-type schemes \cite{ChenStynes2019,KellyKopteva2026,Kopteva2019,Kopteva2021,LiaoLiZhang2018,LiaoMcLeanZhang2019,LiaoMcLeanZhang2021,QuanWu2023,StynesORiordanGracia2017}, the analysis often combines local consistency estimates with discrete barriers, energy estimates, or fractional Gr\"onwall inequalities. Higher-order schemes may require positivity properties of the discrete kernels, additional solution regularity, or restrictions on adjacent step ratios. Examples of the latter include $\tau_{k+1}/\tau_k \ge 4/7$ in \cite{LiaoMcLeanZhang2021} and $0.4573 \le \tau_{k+1}/\tau_k \le 3.5615$ in \cite{QuanWu2023}.

An alternative variational approach rewrites \eqref{eq:model} in the integro-differential form $\partial_t u + D_{0+}^{1-\alpha} A u = D_{0+}^{1-\alpha} f$ and applies discontinuous Galerkin methods with upwind jump terms across time levels \cite{McLeanMustapha2009,Mustapha2015,MustaphaMcLean2011,MustaphaMcLean2012,MustaphaMcLean2013}. For this formulation, McLean and Mustapha \cite{McLeanMustapha2015} derived nodal error bounds for the piecewise-constant $\mathrm{dG}$ method on uniform time grids. Li, Luo, and Xie \cite{LiLuoXie2022FCAA} obtained energy-norm and space-time $L^2$ error estimates for the piecewise-constant upwind $\mathrm{dG}$ method on general time partitions. For zero initial data and uniform time steps, they also used Laplace transforms to derive $L^\infty(0,T;L^2(\Omega))$ error bounds with logarithmic factors. For higher polynomial degrees $p\ge1$, the discontinuous Petrov--Galerkin method of \cite{MustaphaAbdallahFurati2014} uses the same degree on every time interval. In our notation, the resulting $L^\infty(0,T;L^2(\Omega))$ error bound on suitably graded grids, written in terms of the maximum step size $\tau_{\max}$, is of order $O(\tau_{\max}^{p+(1-\alpha)/2})$. The corresponding bound for the $h$-version of the upwind $\mathrm{dG}$ method in \cite{Mustapha2015} is $O(\tau_{\max}^{\max\{2,p\}-(1-\alpha)/2})$. See also \cite{MustaphaMcLeanDick2024} for an $\alpha$-robust second-order scheme.

Here we apply the discontinuous Galerkin method of degree $p\ge0$, denoted by $\mathrm{dG}(p)$, directly to the Riemann--Liouville formulation \eqref{eq:model}. The method uses piecewise polynomials in time and has no jump penalty terms. Its bilinear form is coercive on ${}_0 H^{\alpha/2}(0,T; X) \cap L^2(0,T; D(A^{1/2}))$ \cite{LiLuoXie2019SINUM,LiWangXie2020}. The energy estimate cannot control point values because ${}_0 H^{\alpha/2}(0,T)$ does not embed into $L^\infty(0,T)$.

For $p=0$, Li, Wang, and Xie \cite[Lemmas~3.1 and~3.3]{LiWangXie2020} derived pointwise error estimates on graded grids using the positivity and monotonicity of the discrete Green's function. For $p\ge1$, this function can change sign even on the last cell, as we explain in Section~\ref{sec:framework}. The monotonicity argument therefore does not apply directly. For higher-order methods on graded grids, Zhang et al.~\cite{ZhangZengJiangZhang2025} obtained time-integrated $L^2$ error estimates and developed a fast algorithm based on sums of exponentials. These estimates leave open the question of convergence in $L^\infty(0,T;X)$.

For classical parabolic problems ($\alpha = 1$), pointwise $\mathrm{dG}(p)$ best-approximation estimates \cite{LeykekhmanVexler2016SINUM} (cf.\ \cite{Schatz1998}) and standard discrete maximal-regularity bounds \cite{LeykekhmanVexler2017NM} involve logarithmic factors in the time step. The logarithmic factor in discrete maximal $L^q$-regularity ($1 < q < \infty$) at $\alpha = 1$ was removed for $\mathrm{dG}$ methods on quasi-uniform partitions in \cite{KashiwabaraKemmochi2024}. Akrivis and Larsson \cite{AkrivisLarsson2026} subsequently used discrete maximal regularity to derive a priori and a posteriori error estimates on uniform grids in UMD Banach spaces. These results for finite $q$ do not give the endpoint estimate in $L^\infty$.

For the direct $\mathrm{dG}(p)$ method with $p\ge1$ on graded grids, two questions appear to be open. Can we bound the scalar Ritz projection error in $L^\infty(0,T)$ by the best approximation error with a constant independent of the spectral parameter $\lambda\ge0$? Can we then bound the error in $L^\infty(0,T;X)$ without a logarithmic factor? We prove both estimates for all $p\ge0$ under the mesh conditions in Assumption~\ref{ass:mesh_reg}, which require that later time steps not shrink systematically relative to earlier ones. These conditions hold on uniform and quasi-uniform grids, power-graded grids $t_j=T(j/J)^\sigma$ with $\sigma\ge1$, and the local perturbations in Proposition~\ref{prop:three_meshes}\textup{(iii)}, whereas geometrically decreasing steps $\tau_j\propto q^j$ ($0<q<1$) violate them (Remark~\ref{rem:sharp_threshold}\textup{(i)} and Figure~\ref{fig:growth}).

On a partition $0=t_0<t_1<\dots<t_J=T$, let $\cW_{\tau,p}$ be the space of piecewise polynomials of degree at most $p$. Write $Q_{\tau,p}$ for the cellwise $L^2$ projection onto this space and $\Pi_{\tau,p}^\lambda$ for the scalar $\mathrm{dG}(p)$ Ritz projection. For $\lambda\ge0$, $1\le m\le J$, and $y\in {}_0H^{\alpha/2}(0,T)\cap L^\infty(0,t_m)$, Theorem~\ref{thm:main_dgp} gives
\[
\begin{aligned}
\inf_{w \in \cW_{\tau,p}} \norm{y - w}_{L^\infty(0,t_m)}
&\le \norm{y - \Pi_{\tau,p}^\lambda y}_{L^\infty(0,t_m)} \\
&\le C_{\alpha,p,\mathrm{mesh}} \norm{(I - Q_{\tau,p}) y}_{L^\infty(0,t_m)} \\
&\le (1 + \kappa_p) C_{\alpha,p,\mathrm{mesh}} \inf_{w \in \cW_{\tau,p}} \norm{y - w}_{L^\infty(0,t_m)}.
\end{aligned}
\]
Here $\kappa_p$ is the $L^\infty$ operator norm of $Q_{\tau,p}$, and $C_{\alpha,p,\mathrm{mesh}}$ depends only on $\alpha$, $p$, and the mesh regularity constants. In particular, the bound is uniform in $\lambda$.

Let $\{\phi_n\}$ be an orthonormal eigenbasis of $A$, and let $U$ be the $\mathrm{dG}(p)$ solution. Applying the scalar estimate to each mode $u^n(t)=\ipp{u(t)}{\phi_n}_X$ and using Parseval's identity, we obtain
\[
\norm{u - U}_{L^\infty(0,T; X)}
\le C_{\alpha,p,\mathrm{mesh}} \left(\sum_{n=0}^\infty \norm{(I - Q_{\tau,p}) u^n}_{L^\infty(0,T)}^2\right)^{1/2}.
\]
This bound holds whenever the right-hand side is finite; unlike the two-sided scalar estimate, it provides only an upper bound because different modes can reach their peak projection errors at different times (Remark~\ref{rem:extensions}\textup{(ii)}).

Suppose now that $f\equiv0$ and $u_0\in D(A^\nu)$ with $0<\nu\le1$. On uniform and quasi-uniform grids the first time step limits the order in our estimate to $\nu\alpha$. On the graded grid $t_j=T(j/J)^\sigma$, the first step has length $TJ^{-\sigma}$, and the order becomes $\min\{\sigma\nu\alpha,p+1\}$. Increasing $p$ does not require more spatial regularity of $u_0$. Indeed, Lemma~\ref{lem:modal_reg} bounds the $k$th time derivative of $E_{\alpha,1}(-\lambda_n t^\alpha)$ by $C_{\alpha,k}\lambda_n^\nu t^{\nu\alpha-k}$, where the power of $\lambda_n$ is independent of $k$.

The key step is to compare the Ritz projection with the local $L^2$ projection at a fixed time. Theorem~\ref{thm:duality} expresses their difference as an integral involving a discrete Green's function. We need to bound the $L^1$ error in projecting the fractional derivative of this Green's function onto piecewise polynomials. For $p=0$, we use the monotonicity of the discrete Green's function. For $p\ge1$, we subtract the continuous Green's function and estimate the difference in a weighted energy norm. The weight introduces an extra term, which we estimate by solving a backward problem.

Section~\ref{sec:prelim} collects the fractional calculus and approximation estimates. Section~\ref{sec:framework} derives the pointwise duality identity, and Section~\ref{sec:stability} establishes the uniform $L^1$ bound. Section~\ref{sec:convergence} proves the quasi-optimality and convergence results. Sections~\ref{sec:num} and~\ref{sec:conc} present numerical experiments and concluding remarks, respectively.
\section{Preliminaries}\label{sec:prelim}
We use the following notation. For an open interval $\omega\subset\R$, we write $\ip{v}{w}_\omega:=\int_\omega v(t)w(t)\,\mathrm{d}t$ whenever $vw\in L^1(\omega)$. For a Banach space $W$, $\ip{\cdot}{\cdot}_W$ denotes the duality pairing between $W^*$ and $W$. We write $\chi_E$ for the characteristic function of a measurable set $E$. We set $\N:=\{0,1,2,\ldots\}$, $\N_{>0}:=\{1,2,\ldots\}$, and $(a)_+:=\max\{a,0\}$. For $\beta\in\R$, we use the convention $(a)_+^\beta=a^\beta$ if $a>0$ and $(a)_+^\beta=0$ otherwise. Constants denoted by $C$ may change from line to line. Their subscripts indicate the parameters on which they depend.

\subsection{Fractional Sobolev spaces and Riemann--Liouville operators}
Let $a<b$ be finite and $1\le r\le\infty$. We use the usual spaces $L^r(a,b)$ and $W^{1,r}(a,b)=\{v\in L^r(a,b):v'\in L^r(a,b)\}$, where $v'$ is the weak derivative. For $m\in\N_{>0}$ we write $H^m(a,b)=W^{m,2}(a,b)$. To specify the conditions at $a$, we set ${}_0H^0(a,b)=L^2(a,b)$ and
\[
 {}_0H^m(a,b)=\{v\in H^m(a,b):v^{(k)}(a)=0,\ 0\le k<m\},\qquad
 \norm{v}_{{}_0H^m(a,b)}=\norm{v^{(m)}}_{L^2(a,b)}.
\]
For $0<\theta<1$, we define ${}_0H^{m-1+\theta}(a,b)=({}_0H^{m-1}(a,b),{}_0H^m(a,b))_{\theta,2}$ by real interpolation \cite{Lunardi2018}. We define ${}^0H^\gamma(a,b)$ for $\gamma\ge0$ in the same way, with the conditions imposed at $b$. For $0<\gamma<1$, the space $H^\gamma(a,b)=(L^2(a,b),H^1(a,b))_{\gamma,2}$ has the equivalent norm
\[
  \left(\norm{v}_{L^2(a,b)}^2 + \iint_{(a,b)^2}\frac{\abs{v(x)-v(y)}^2}{\abs{x-y}^{1+2\gamma}}\,\mathrm{d}x\,\mathrm{d}y\right)^{1/2}
\]
\cite{Lunardi2018,Tartar2007}. For $\gamma \in (0, 1/2)$, ${}_0 H^\gamma(a,b) = {}^0 H^\gamma(a,b) = H^\gamma(a,b)$ with equivalent norms and continuous embedding $H^\gamma(a,b) \hookrightarrow L^{2/(1-2\gamma)}(a,b)$. For $\gamma < 0$, we set ${}_0 H^\gamma(a,b) := ({}_0 H^{-\gamma}(a,b))^*$ and ${}^0 H^\gamma(a,b) := ({}^0 H^{-\gamma}(a,b))^*$.

For $\gamma < 0$ and $v \in L^1(a,b)$, the Riemann--Liouville fractional integrals are
\[
  (D_{a+}^\gamma v)(t) := \frac{1}{\Gamma(-\gamma)} \int_a^t (t - s)^{-\gamma - 1} v(s)\,\mathrm{d}s, \qquad
  (D_{b-}^\gamma v)(t) := \frac{1}{\Gamma(-\gamma)} \int_t^b (s - t)^{-\gamma - 1} v(s)\,\mathrm{d}s,
\]
where $\Gamma$ is the gamma function. We set $D_{a+}^0=D_{b-}^0=I$. For $j-1<\gamma\le j$ with $j\in\N_{>0}$, we define the fractional derivatives by
\[
 D_{a+}^\gamma v=D^jD_{a+}^{\gamma-j}v,\qquad
 D_{b-}^\gamma v=(-D)^jD_{b-}^{\gamma-j}v,\qquad D=\frac{\mathrm d}{\mathrm dt}.
\]
For $0<\beta\le\gamma<\beta+1/2$, we extend $D_{a+}^\gamma$ to a continuous map from ${}_0H^\beta(a,b)$ to ${}^0H^{\beta-\gamma}(a,b)$ by setting
\[
 \ip{D_{a+}^\gamma v}{w}_{{}^0H^{\gamma-\beta}(a,b)}
 :=\ip{D_{a+}^\beta v}{D_{b-}^{\gamma-\beta}w}_{(a,b)}.
\]
Interchanging the two endpoints gives the corresponding definition of $D_{b-}^\gamma$. We use the left-sided derivative in the forward problem and the right-sided derivative in the backward problem. The next lemma gives the coercivity and integration by parts formulas we need \cite{ErvinRoop2006,LuoLiXie2019}.

\begin{lemma}\label{lem:frac_op}
Let $-\infty < a < b < \infty$.
\begin{enumerate}
  \item[\textup{(i)}] If $\gamma \in (0, 1/2)$, then for all $v \in {}_0 H^\gamma(a,b) = {}^0 H^\gamma(a,b)$,
  \[
    \cos(\gamma\pi)\norm{D_{a+}^\gamma v}_{L^2(a,b)}^2 \le \ip{D_{a+}^\gamma v}{D_{b-}^\gamma v}_{(a,b)} \le \sec(\gamma\pi)\norm{D_{a+}^\gamma v}_{L^2(a,b)}^2,
  \]
  and the same bounds hold with $D_{b-}^\gamma v$ in place of $D_{a+}^\gamma v$. Hence $\norm{D_{a+}^\gamma v}_{L^2(a,b)} \le \sec(\gamma\pi)\norm{D_{b-}^\gamma v}_{L^2(a,b)}$ (and vice versa), and both are equivalent to $\norm{v}_{{}_0 H^\gamma(a,b)}$.
  \item[\textup{(ii)}] If $\gamma \in (0,1)$, $v \in {}_0 H^{\gamma/2}(a,b)$, and $w \in {}^0 H^{\gamma/2}(a,b)$, then
  \[
    \ip{D_{a+}^\gamma v}{w}_{{}^0 H^{\gamma/2}(a,b)} = \ip{D_{b-}^\gamma w}{v}_{{}_0 H^{\gamma/2}(a,b)}.
  \]
  Moreover, this pairing equals $\ip{D_{b-}^\gamma w}{v}_{(a,b)}$ whenever $D_{b-}^\gamma w \in L^{2/(1+\gamma)}(a,b)$, and equals $\ip{D_{a+}^\gamma v}{w}_{(a,b)}$ whenever $D_{a+}^\gamma v \in L^{2/(1+\gamma)}(a,b)$.
\end{enumerate}
\end{lemma}

\subsection{Spectral representation and solution regularity}
Let $\{\phi_n\}_{n\in\N}$ be an orthonormal basis of $X$ with $A\phi_n=\lambda_n\phi_n$ and $0<\lambda_0\le\lambda_1\le\cdots\to\infty$. For $\beta\ge0$, a function $v\in X$ belongs to $D(A^\beta)$ if and only if
\[
 \norm{v}_{D(A^\beta)}^2:=\sum_{n=0}^\infty\lambda_n^{2\beta}|c_n|^2<\infty,\qquad c_n=\ipp{v}{\phi_n}_X.
\]

The Mittag-Leffler function $E_{\alpha,\beta}(z) := \sum_{k=0}^\infty \frac{z^k}{\Gamma(k\alpha + \beta)}$ ($0 < \alpha < 1$, $\beta \in \R$) satisfies \cite[Theorem~1.6]{Podlubny1999}
\begin{equation}\label{eq:ML_bound}
  \abs{E_{\alpha,\beta}(-x)} \le \frac{C_{\alpha,\beta}}{1 + x} \qquad \forall\, x > 0.
\end{equation}
When $\beta=\alpha-r$ with $r\in\N$, the coefficient of $x^{-1}$ in the asymptotic expansion is $1/\Gamma(-r)=0$ \cite[Theorem~1.4]{Podlubny1999}. This gives the stronger bound
\begin{equation}\label{eq:ML_quad}
  \abs{E_{\alpha,\alpha - r}(-x)} \le \frac{C_{\alpha,r}}{1 + x^2} \qquad \forall\, x \ge 0,\ \forall\, r \in \N.
\end{equation}
Furthermore, $0 < E_{\alpha,1}(-x) \le 1$ and $0 \le E_{\alpha,\alpha}(-x) \le \frac{1}{\Gamma(\alpha)}$ on $[0,\infty)$. For $\lambda \ge 0$ and $z > 0$, we define the nonnegative Mittag-Leffler kernel $k_\lambda(z) := z^{\alpha-1} E_{\alpha,\alpha}(-\lambda z^\alpha)$. Since $\lambda k_\lambda(z) = -\frac{\mathrm{d}}{\mathrm{d}z} E_{\alpha,1}(-\lambda z^\alpha)$ and $\lim_{x \to \infty} E_{\alpha,1}(-x) = 0$ by \eqref{eq:ML_bound}, we have $\int_0^\infty \lambda k_\lambda(z)\,\mathrm{d}z = E_{\alpha,1}(0) = 1$ for all $\lambda > 0$.

When $f \equiv 0$, the solution of \eqref{eq:model} admits the eigenfunction expansion \cite{SakamotoYamamoto2011}
\begin{equation}\label{eq:sol_rep}
  u(t) = \sum_{n=0}^\infty u^n(t)\phi_n, \qquad u^n(t) := E_{\alpha,1}(-\lambda_n t^\alpha)\ipp{u_0}{\phi_n}_X, \quad 0 \le t \le T,
\end{equation}
and belongs to ${}_0 H^{\alpha/2}(0,T; X) \cap L^2(0,T; D(A^{1/2}))$ for every $u_0 \in X$. The next lemma bounds the temporal derivatives of each eigenmode with a power of $\lambda$ independent of the derivative order $m$.

\begin{lemma}\label{lem:modal_reg}
Let $0 < \alpha < 1$, $0 \le \nu \le 1$, and $m \in \N_{>0}$. For any $\lambda > 0$, $e_\lambda(t) := E_{\alpha,1}(-\lambda t^\alpha) \in {}_0 H^{\alpha/2}(0,T) \cap C^\infty((0,T]) \cap C([0,T])$ satisfies
\begin{equation}\label{eq:modal_deriv}
  \abs{e_\lambda^{(m)}(t)} \le C_{\alpha,m} \frac{\lambda t^{\alpha - m}}{1 + \lambda t^\alpha} \le C_{\alpha,m} \lambda^\nu t^{\nu\alpha - m}, \qquad 0 < t \le T.
\end{equation}
\end{lemma}

\begin{proof}
Since $\alpha/2 < 1/2$ and $e_\lambda$ is $\alpha$-H\"older continuous on $[0,T]$, $e_\lambda \in H^{\alpha/2}(0,T) = {}_0 H^{\alpha/2}(0,T)$. Termwise differentiation of $e_\lambda(t) - 1 = \sum_{k=1}^\infty \frac{(-\lambda t^\alpha)^k}{\Gamma(k\alpha + 1)}$ gives $e_\lambda^{(m)}(t) = -\lambda t^{\alpha - m} E_{\alpha,\alpha + 1 - m}(-\lambda t^\alpha)$. Combining \eqref{eq:ML_bound} with $\frac{(\lambda t^\alpha)^{1-\nu}}{1 + \lambda t^\alpha} \le 1$ proves \eqref{eq:modal_deriv}.
\end{proof}

\subsection{Temporal partitions, broken spaces, and local \texorpdfstring{$L^2$}{L2}-projections}
Let $\cT_\tau : 0 = t_0 < t_1 < \dots < t_J = T$ ($T > 0$, $J \in \N_{>0}$) be an arbitrary partition of $[0,T]$ with cells $I_j := (t_{j-1}, t_j)$, step sizes $\tau_j := t_j - t_{j-1}$ ($1 \le j \le J$), $\tau_{\max} := \max_{1 \le j \le J} \tau_j$, and $\tau_{\min} := \min_{1 \le j \le J} \tau_j$. For a Hilbert space $Y$ and $q \in \N$, let $\cP_q(I_j; Y)$ denote the space of polynomials of degree at most $q$ on $I_j$ with values in $Y$, and write $\cP_q(I_j) := \cP_q(I_j; \R)$. For $p, q \in \N$, define the broken polynomial and broken Sobolev spaces
\begin{align*}
  W_{\tau,p} &:= \big\{ V \in L^\infty(0,T; D(A^{1/2})) : V|_{I_j} \in \cP_p(I_j; D(A^{1/2})) \ \forall\, 1 \le j \le J \big\}, \\
  \cW_{\tau,q} &:= \big\{ w \in L^\infty(0,T) : w|_{I_j} \in \cP_q(I_j) \ \forall\, 1 \le j \le J \big\}, \\
  H^1(\cT_\tau) &:= \big\{ v \in L^2(0,T) : v|_{I_j} \in H^1(I_j) \ \forall\, 1 \le j \le J \big\}.
\end{align*}
For every $q\in\N$, we have $\cW_{\tau,q}\subset H^1(\cT_\tau)$. For $v\in H^1(\cT_\tau)$, we take the weak derivative separately on each cell, so $(v')|_{I_j}=(v|_{I_j})'$. Each restriction $v|_{I_j}$ has a continuous representative on $[t_{j-1},t_j]$. We denote its endpoint values by $v(t_{j-1}^+)$ and $v(t_j^-)$. The jumps at the initial and interior nodes are
\[
  \jump{v}_0 := v(0^+), \qquad \jump{v}_{j-1} := v(t_{j-1}^+) - v(t_{j-1}^-) \quad (2 \le j \le J).
\]
For $w\in\cW_{\tau,q}$, the fractional integral $D_{0+}^{\alpha-1}w$ is continuous on $[0,T]$ and smooth on each open cell. A jump at $t_{j-1}$ contributes a term proportional to $(t-t_{j-1})^{-\alpha}$ to its derivative on $I_j$. The analogous statement holds for the right-sided integral at the right endpoint of each cell. Consequently, $D_{0+}^\alpha w, D_{T-}^\alpha w \in L^r(0,T)$ for all $1 \le r < \alpha^{-1}$ (including $r = 2/(1+\alpha)$ and $r = 1$), and $w \in {}_0 H^{\alpha/2}(0,T) \cap {}^0 H^{\alpha/2}(0,T)$.

For $Y = X$ or $\R$, let $Q_{\tau,p} : L^1(0,T; Y) \to L^\infty(0,T; Y)$ denote the cellwise $L^2$-orthogonal projection onto degree-$p$ polynomials, defined on each cell $I_j$ by
\[
  \int_{t_{j-1}}^{t_j} \ipp{v(t) - (Q_{\tau,p} v)(t)}{q(t)}_Y\,\mathrm{d}t = 0 \qquad \forall\, q \in \cP_p(I_j; Y),\ 1 \le j \le J.
\]
By affine invariance and $L^2$-symmetry, $\kappa_p := \norm{Q_{\tau,p}}_{L^\infty(I_j) \to L^\infty(I_j)} = \norm{Q_{\tau,p}}_{L^1(I_j) \to L^1(I_j)} \le C_p$ ($\kappa_0 = 1$), and Lebesgue's lemma gives, for all $v \in L^\infty(I_j)$,
\begin{equation}\label{eq:Lebesgue_Q}
  \inf_{q \in \cP_p(I_j)} \norm{v - q}_{L^\infty(I_j)} \le \norm{(I - Q_{\tau,p}) v}_{L^\infty(I_j)} \le (1 + \kappa_p) \inf_{q \in \cP_p(I_j)} \norm{v - q}_{L^\infty(I_j)}.
\end{equation}

\subsection{Auxiliary fractional estimates}\label{subsec:frac_tools}
The following estimates will be used in the stability analysis for $p\ge1$. Only part~\textup{(iii)} requires a restriction on the time steps.

\begin{lemma}\label{lem:frac_tools}
Let $0 < \alpha < 1$, $T > 0$, and $\cT_\tau : 0 = t_0 < t_1 < \dots < t_J = T$ ($J \in \N_{>0}$) be an arbitrary partition of $[0,T]$ with cells $I_k = (t_{k-1}, t_k)$ and step sizes $\tau_k = t_k - t_{k-1}$ ($1 \le k \le J$).
\begin{enumerate}
  \item[\textup{(i)}] For every $v \in {}_0 H^{\alpha/2}(0,T)$,
  \begin{equation}\label{eq:frac_Hardy}
    \norm{t^{-\alpha/2} v}_{L^2(0,T)} \le \frac{\sqrt{\pi}}{\Gamma\big(\frac{1 + \alpha}{2}\big)} \norm{D_{0+}^{\alpha/2} v}_{L^2(0,T)}.
  \end{equation}
  \item[\textup{(ii)}] For every $v \in H^1(\cT_\tau)$, we have $v \in {}^0 H^{\alpha/2}(0,T)$ and
  \begin{equation}\label{eq:broken_H1_loc}
    \norm{D_{T-}^{\alpha/2} v}_{L^2(0,T)}^2 \le C_\alpha \sum_{k=1}^J \Big( \tau_k^{-\alpha} \norm{v}_{L^2(I_k)}^2 + \tau_k^{2-\alpha} \norm{v'}_{L^2(I_k)}^2 \Big).
  \end{equation}
  \item[\textup{(iii)}] Suppose there exists a constant $\rho \ge 1$ such that $\tau_k \le \rho \tau_{k-1}$ for all $2 \le k \le J$. Then for any $q \in \N$ and every $w \in \cW_{\tau,q}$,
  \begin{equation}\label{eq:jump_slope_coer}
    \sum_{k=1}^J \tau_k^{1-\alpha}\Big( \abs{\jump{w}_{k-1}}^2 + \tau_k^2 \norm{w'}_{L^\infty(I_k)}^2 \Big) \le C_{\alpha,q,\rho} \norm{D_{0+}^{\alpha/2} w}_{L^2(0,T)}^2.
  \end{equation}
  \item[\textup{(iv)}] For any $R \in \R$ and $v \in L^1(0,T)$ satisfying $D_{0+}^{\alpha - 1} v \in W^{1, 2/(1+\alpha)}(0,T)$, we have $D_{0+}^{\alpha - 1}((t + R)v) \in W^{1, 2/(1+\alpha)}(0,T)$ and
  \begin{equation}\label{eq:comm_fwd}
    D_{0+}^\alpha\big((t + R) v\big)(t) = (t + R)(D_{0+}^\alpha v)(t) + \alpha (D_{0+}^{\alpha - 1} v)(t) \qquad \text{for a.e.\ } t \in (0,T).
  \end{equation}
  If, in addition, $v \in {}_0 H^{\alpha/2}(0,T)$, then $(t + R)v \in {}_0 H^{\alpha/2}(0,T)$ and, for every $w \in {}^0 H^{\alpha/2}(0,T)$,
  \begin{equation}\label{eq:comm_pair}
    \ip{D_{0+}^\alpha v}{(t + R) w}_{(0,T)} = \ip[\big]{D_{0+}^{\alpha/2}\big((t + R) v\big)}{D_{T-}^{\alpha/2} w}_{(0,T)} - \alpha \ip{D_{0+}^{\alpha - 1} v}{w}_{(0,T)}.
  \end{equation}
\end{enumerate}
\end{lemma}

\begin{proof}
(i) Set $\gamma:=\alpha/2$, $f:=D_{0+}^{\gamma}v\in L^2(0,T)$, and $\omega(t):=t^{-1/2}$. By fractional integral inversion on ${}_0H^\gamma(0,T)$ ($\gamma\in(0,1/2)$) \cite{ErvinRoop2006,Podlubny1999}, $v=D_{0+}^{-\gamma}f$, so
\[
  t^{-\gamma}v(t)=\int_0^TK(t,\zeta)f(\zeta)\,\mathrm{d}\zeta,
  \qquad K(t,\zeta):=\frac{1}{\Gamma(\gamma)}t^{-\gamma}(t-\zeta)_+^{\gamma-1}.
\]
With $M_\gamma:=\sqrt{\pi}/\Gamma(\gamma+1/2)$, the beta integral and the substitution $t=\zeta/u$ on $(\zeta,\infty)$ give
$\int_0^TK(t,\zeta)\omega(\zeta)\,\mathrm{d}\zeta=M_\gamma\omega(t)$ and
$\int_0^TK(t,\zeta)\omega(t)\,\mathrm{d}t\le M_\gamma\omega(\zeta)$,
so Schur's test yields \eqref{eq:frac_Hardy}.

\medskip
(ii) Split $(0,T)^2$ into the diagonal squares $I_k\times I_k$ ($1\le k\le J$) and the off-diagonal rectangles $I_k\times I_j$ ($j\ne k$). On $I_k\times I_k$, $|v(x)-v(y)|^2\le|x-y|\,\norm{v'}_{L^2(I_k)}^2$ integrates against $|x-y|^{-1-\alpha}$ to $\frac{2}{(1-\alpha)(2-\alpha)}\tau_k^{2-\alpha}\norm{v'}_{L^2(I_k)}^2$. For $j\ne k$, $|a-b|^2\le2|a|^2+2|b|^2$ and symmetry bound the off-diagonal sum by
\[
  4\sum_{k=1}^J\int_{I_k}|v(x)|^2\left(\int_{\R\setminus I_k}|x-y|^{-1-\alpha}\,\mathrm{d}y\right)\mathrm{d}x
  =\frac4\alpha\sum_{k=1}^J\int_{I_k}|v(x)|^2\Big((x-t_{k-1})^{-\alpha}+(t_k-x)^{-\alpha}\Big)\mathrm{d}x.
\]
We use this bound together with $\norm{v}_{L^\infty(I_k)}^2\le2\tau_k^{-1}\norm{v}_{L^2(I_k)}^2+2\tau_k\norm{v'}_{L^2(I_k)}^2$. It follows that the integral $\iint_{(0,T)^2}|v(x)-v(y)|^2|x-y|^{-1-\alpha}\,\mathrm{d}x\,\mathrm{d}y$ is bounded by a constant times the sum in \eqref{eq:broken_H1_loc}. Thus $v\in H^{\alpha/2}(0,T)={}^0H^{\alpha/2}(0,T)$ ($\alpha/2<1/2$). By Lemma~\ref{lem:frac_op}(i) and the Gagliardo--Slobodeckij norm equivalence on $(0,1)$ \cite{Lunardi2018,Tartar2007}, rescaling $t=T\hat t$ gives, with $C_\alpha'$ independent of $T$,
\[
  \norm{D_{T-}^{\alpha/2}v}_{L^2(0,T)}^2
  \le C_\alpha'\left(T^{-\alpha}\norm{v}_{L^2(0,T)}^2
  +\iint_{(0,T)^2}\frac{|v(x)-v(y)|^2}{|x-y|^{1+\alpha}}\,\mathrm{d}x\,\mathrm{d}y\right).
\]
Since $T^{-\alpha}\le\tau_k^{-\alpha}$ for each $1\le k\le J$, \eqref{eq:broken_H1_loc} follows.

\medskip
(iii) By Lemma~\ref{lem:frac_op}(i) and the Gagliardo--Slobodeckij norm equivalence on $(0,1)$ \cite{Lunardi2018,Tartar2007}, rescaling $t=T\hat t$ gives, with $C_\alpha$ independent of $T$,
\begin{equation}\label{eq:jump_tools_seminorm}
  \iint_{(0,T)^2}\frac{|w(x)-w(y)|^2}{|x-y|^{1+\alpha}}\,\mathrm{d}x\,\mathrm{d}y
  \le C_\alpha\norm{D_{0+}^{\alpha/2}w}_{L^2(0,T)}^2.
\end{equation}
The slope terms vanish for $q=0$. For $q\ge1$, the $H^{\alpha/2}(0,1)$ seminorm is a norm on $\{\hat p\in\cP_q(0,1):\hat p(0)=0\}$. By finite-dimensional norm equivalence, it controls $\norm{\hat p'}_{L^\infty(0,1)}$. We apply this bound to $\hat p(\hat x):=w(t_{k-1}+\tau_k\hat x)-w(t_{k-1}^+)$, rescale to $I_k$, and sum over the disjoint squares $I_k\times I_k$ via \eqref{eq:jump_tools_seminorm} to obtain
\begin{equation}\label{eq:jump_tools_slopes}
  \sum_{k=1}^J\tau_k^{3-\alpha}\norm{w'}_{L^\infty(I_k)}^2
  \le C_{\alpha,q}\norm{D_{0+}^{\alpha/2}w}_{L^2(0,T)}^2.
\end{equation}
For the interior jumps, consider functions $\hat w$ that are polynomials of degree at most $q$ on each of $(-1,0)$ and $(0,1)$ and satisfy $\hat w(0^-)=0$. On this space the $H^{\alpha/2}(-1,1)$ seminorm is a norm and controls $|\hat w(0^+)|$. With $r_k:=\frac12\min\{\tau_{k-1},\tau_k\}\ge(2\rho)^{-1}\tau_k$, the intervals $J_k:=(t_{k-1}-r_k,t_{k-1}+r_k)$ ($2\le k\le J$) are pairwise disjoint in $(0,T)$. Rescaling $\hat w(\hat x):=w(t_{k-1}+r_k\hat x)-w(t_{k-1}^-)$ to $J_k$ and summing over $J_k\times J_k$ via \eqref{eq:jump_tools_seminorm} give
\begin{equation}\label{eq:jump_tools_interior}
  \sum_{k=2}^J\tau_k^{1-\alpha}|\jump{w}_{k-1}|^2
  \le C_{\alpha,q,\rho}\norm{D_{0+}^{\alpha/2}w}_{L^2(0,T)}^2.
\end{equation}
For the initial jump we use
\[
 |\jump{w}_0|^2\le2|w(t)|^2+2t^2\norm{w'}_{L^\infty(I_1)}^2,\qquad t\in I_1.
\]
Integrating against $t^{-\alpha}$ on $I_1$ and applying \eqref{eq:frac_Hardy} and \eqref{eq:jump_tools_slopes} give the required bound for $\tau_1^{1-\alpha}|\jump{w}_0|^2$. Together with \eqref{eq:jump_tools_slopes}--\eqref{eq:jump_tools_interior}, this proves \eqref{eq:jump_slope_coer}.

\medskip
(iv) Writing $\zeta+R=(t+R)-(t-\zeta)$ in the integral definition of $D_{0+}^{\alpha-1}((t+R)v)$ gives $D_{0+}^{\alpha-1}((t+R)v)=(t+R)D_{0+}^{\alpha-1}v-(1-\alpha)D_{0+}^{\alpha-2}v$. Since $(D_{0+}^{\alpha-2}v)'=D_{0+}^{\alpha-1}v\in W^{1,2/(1+\alpha)}(0,T)$, differentiating yields $D_{0+}^{\alpha-1}((t+R)v)\in W^{1,2/(1+\alpha)}(0,T)$ and the fractional Leibniz rule \eqref{eq:comm_fwd} (cf.\ \cite[Section~2.7.2]{Podlubny1999}). If $v\in{}_0H^{\alpha/2}(0,T)$, then $u:=(t+R)v$ also belongs to this space because the weight is smooth. Hence $u\in L^{2/(1-\alpha)}(0,T)$ and $(D_{0+}^{\alpha-1}u)(0)=0$. Pairing \eqref{eq:comm_fwd} with $w\in{}^0H^{\alpha/2}(0,T)\hookrightarrow L^{2/(1-\alpha)}(0,T)$ and applying Lemma~\ref{lem:frac_op}(ii) to $\ip{D_{0+}^\alpha u}{w}_{(0,T)}$ give \eqref{eq:comm_pair}.
\end{proof}

\section{Pointwise Duality Identity}\label{sec:framework}
For any $p \in \N$ and any partition $\cT_\tau$, the temporal $\mathrm{dG}(p)$ discretization of \eqref{eq:model} seeks $U \in W_{\tau,p}$ such that
\begin{equation}\label{eq:dGp}
  \begin{split}
    &\int_0^T \Big( \ipp{(D_{0+}^\alpha U)(t)}{V(t)}_X + \ipp{A^{1/2} U(t)}{A^{1/2} V(t)}_X \Big)\,\mathrm{d}t \\
    &\qquad = \int_0^T \ipp{(D_{0+}^\alpha u_0)(t) + f(t)}{V(t)}_X\,\mathrm{d}t \qquad \forall\, V \in W_{\tau,p}.
  \end{split}
\end{equation}
A weak solution $u \in {}_0 H^{\alpha/2}(0,T; X) \cap L^2(0,T; D(A^{1/2}))$ of \eqref{eq:model} satisfies
\[
  \int_0^T \Big( \ipp{D_{0+}^{\alpha/2} u}{D_{T-}^{\alpha/2} V}_X + \ipp{A^{1/2} u}{A^{1/2} V}_X \Big)\,\mathrm{d}t
  = \int_0^T \ipp{D_{0+}^\alpha u_0 + f}{V}_X\,\mathrm{d}t
  \qquad \forall\, V \in W_{\tau,p}.
\]
Subtracting \eqref{eq:dGp} and using Lemma~\ref{lem:frac_op}(ii) give Galerkin orthogonality
\begin{equation}\label{eq:Gal_orth}
  \int_0^T \Big( \ipp{D_{0+}^{\alpha/2}(u - U)}{D_{T-}^{\alpha/2} V}_X + \ipp{A^{1/2}(u - U)}{A^{1/2} V}_X \Big)\,\mathrm{d}t = 0 \qquad \forall\, V \in W_{\tau,p}.
\end{equation}
We first check that \eqref{eq:dGp} has a unique solution. The space $W_{\tau,p}$ is complete in the energy norm
\[
 \big(\norm{D_{0+}^{\alpha/2}V}_{L^2(0,T;X)}^2+\norm{A^{1/2}V}_{L^2(0,T;X)}^2\big)^{1/2}.
\]
The inverse inequality for polynomials on each cell gives
\[
 \norm{V}_{L^\infty(0,T;X)}
 \le (p+1)\tau_{\min}^{-1/2}\norm{V}_{L^2(0,T;X)}
 \le (p+1)\lambda_0^{-1/2}\tau_{\min}^{-1/2}\norm{A^{1/2}V}_{L^2(0,T;X)}.
\]
Since $D_{0+}^\alpha u_0+f\in L^1(0,T;X)$, the right-hand side of \eqref{eq:dGp} is continuous in the energy norm. Lemma~\ref{lem:frac_op}\textup{(i)} and the Lax--Milgram theorem now give existence and uniqueness. Testing \eqref{eq:Gal_orth} with $V=U-W$ and taking the infimum over $W\in W_{\tau,p}$ give C\'ea's estimate in the energy norm, which alone cannot bound the error at a given time since ${}_0H^{\alpha/2}(0,T)$ does not embed into $L^\infty(0,T)$.

To analyze the $L^\infty(0,T; X)$ error, we expand $u$ and $U$ in the orthonormal eigenbasis $\{\phi_n\}_{n=0}^\infty$ of $A$. Defining for each spectral parameter $\lambda \ge 0$ the scalar $\mathrm{dG}(p)$ Ritz projection $\Pi_{\tau,p}^\lambda : {}_0 H^{\alpha/2}(0,T) \to \cW_{\tau,p}$ by
\begin{equation}\label{eq:Pi_def}
  \ip{(D_{0+}^\alpha + \lambda)(y - \Pi_{\tau,p}^\lambda y)}{w}_{{}^0 H^{\alpha/2}(0,T)} = 0 \qquad \forall\, w \in \cW_{\tau,p},
\end{equation}
we obtain the modal representation
\[
  U(t) = \sum_{n=0}^\infty \big(\Pi_{\tau,p}^{\lambda_n} u^n\big)(t)\,\phi_n, \qquad u^n(t) := \ipp{u(t)}{\phi_n}_X.
\]
By Parseval's identity in $X$, estimating $\norm{u - U}_{L^\infty(0,T; X)}$ reduces to bounding the scalar projection error $\norm{y - \Pi_{\tau,p}^\lambda y}_{L^\infty(0,T)}$ uniformly with respect to $\lambda > 0$.

\subsection{Regularized discrete Green's function and duality identity}
Fix $1\le m\le J$ and $t_*\in[t_{m-1},t_m]$. At an endpoint we take the value from inside $I_m$. Point evaluation is not continuous on ${}_0H^{\alpha/2}(0,T)$ because $\alpha/2<1/2$. On $\cP_p(I_m)$, however, we can represent point evaluation by integration against a polynomial. Let $\hat L_\ell$ be the Legendre polynomial of degree $\ell$ on $[-1,1]$, normalized by $\hat L_\ell(1)=1$. Then $\norm{\hat L_\ell}_{L^2(-1,1)}^2=2/(2\ell+1)$. We shift these polynomials to $I_m$ by setting $L_{m,\ell}(t)=\hat L_\ell((2t-t_{m-1}-t_m)/\tau_m)$ and define
\[
  \delta_{m,t_*}(t) := \frac{1}{\tau_m} \sum_{\ell=0}^p (2\ell + 1) L_{m,\ell}(t_*) L_{m,\ell}(t), \qquad t \in I_m.
\]
Since $\abs{L_{m,\ell}} \le 1$, Markov's inequality yields, uniformly for $t_* \in [t_{m-1}, t_m]$,
\begin{equation}\label{eq:delta_prop}
  \begin{gathered}
    \int_{t_{m-1}}^{t_m} q(t)\delta_{m,t_*}(t)\,\mathrm{d}t = q(t_*) \qquad \forall\, q \in \cP_p(I_m), \\
    \norm{\delta_{m,t_*}}_{L^\infty(I_m)} \le \frac{(p + 1)^2}{\tau_m}, \qquad
    \norm{\delta_{m,t_*}'}_{L^\infty(I_m)} \le \frac{2 p^2 (p + 1)^2}{\tau_m^2}, \qquad
    \norm{\delta_{m,t_*}}_{L^1(I_m)} \le (p + 1)^2.
  \end{gathered}
\end{equation}
We then define the regularized backward discrete Green's function $G_\lambda^{m,t_*} \in \cW_{\tau,p}$ ($\lambda \ge 0$) by setting $G_\lambda^{m,t_*}|_{(t_m, T)} \equiv 0$ and requiring
\begin{equation}\label{eq:Green_def}
  \ip{w}{(D_{t_m-}^\alpha + \lambda) G_\lambda^{m,t_*}}_{(0,t_m)} = \int_{t_{m-1}}^{t_m} w(t)\delta_{m,t_*}(t)\,\mathrm{d}t = (w|_{I_m})(t_*) \qquad \forall\, w \in \cW_{\tau,p}.
\end{equation}

For $p\ge1$, the discrete Green's function can change sign on $I_m$. To see this, fix the grid and take $t_*=t_m^-$ in \eqref{eq:Green_def}. Testing with polynomials supported on $I_m$ shows that $\lambda G_\lambda^{m,t_*}|_{I_m}$ converges uniformly to $\delta_{m,t_*}$ as $\lambda\to\infty$. Indeed, the matrix for the rescaled unknown on this cell is the mass matrix plus $\lambda^{-1}$ times a fixed matrix. By \eqref{eq:delta_prop}, $\delta_{m,t_*}$ has integral one and is orthogonal to $t_m-t$ on $I_m$. It must therefore change sign, and the same holds for $G_\lambda^{m,t_*}$ for sufficiently large $\lambda$.

To obtain a pointwise identity for all $p\ge0$, write
\[
 y-\Pi_{\tau,p}^\lambda y=(I-Q_{\tau,p})y-(\Pi_{\tau,p}^\lambda y-Q_{\tau,p}y).
\]
The second term belongs to $\cW_{\tau,p}$, so \eqref{eq:Green_def} gives its value at $t_*$. After fractional integration by parts and Galerkin orthogonality, the reaction term drops out because $\lambda G_\lambda^{m,t_*}$ is orthogonal to $(I-Q_{\tau,p})y$ on each cell.

\begin{theorem}\label{thm:duality}
Let $0 < \alpha < 1$, $p \in \N$, $\lambda \ge 0$, and $\cT_\tau$ be any partition of $[0,T]$. For any $y \in {}_0 H^{\alpha/2}(0,T)$, $1 \le m \le J$, and $t_* \in [t_{m-1}, t_m]$,
\begin{equation}\label{eq:duality_id}
  \big(\Pi_{\tau,p}^\lambda y - Q_{\tau,p} y\big)(t_*) = \ip{(I - Q_{\tau,p}) y}{(I - Q_{\tau,p}) D_{t_m-}^\alpha G_\lambda^{m,t_*}}_{(0,t_m)}.
\end{equation}
For fixed $t_*$, the stability functional
\begin{equation}\label{eq:Smp_def}
  S_{m,p}(\lambda; t_*) := \norm{(I - Q_{\tau,p}) D_{t_m-}^\alpha G_\lambda^{m,t_*}}_{L^1(0,t_m)}
\end{equation}
is the norm of the linear functional $y\mapsto[(\Pi_{\tau,p}^\lambda-Q_{\tau,p})y](t_*)$ when $y$ is measured in $L^\infty(0,t_m)$. More precisely,
\begin{equation}\label{eq:exact_opnorm}
  \sup_{\substack{y \in {}_0 H^{\alpha/2}(0,T) \cap C([0,t_m]) \\ \norm{y}_{L^\infty(0,t_m)} = 1}} \abs[\big]{\big(\Pi_{\tau,p}^\lambda y - Q_{\tau,p} y\big)(t_*)} = S_{m,p}(\lambda; t_*).
\end{equation}
\end{theorem}

\begin{proof}
The difference $\Pi_{\tau,p}^\lambda y-Q_{\tau,p}y$ belongs to $\cW_{\tau,p}$, and $G_\lambda^{m,t_*}$ vanishes on $(t_m,T)$. We use \eqref{eq:Green_def} to evaluate the difference at $t_*$. We then integrate by parts using Lemma~\ref{lem:frac_op}\textup{(ii)}, apply \eqref{eq:Pi_def}, and integrate by parts again. This gives
\begin{align*}
  \big(\Pi_{\tau,p}^\lambda y - Q_{\tau,p} y\big)(t_*)
  &= \ip{\Pi_{\tau,p}^\lambda y - Q_{\tau,p} y}{(D_{T-}^\alpha + \lambda) G_\lambda^{m,t_*}}_{(0,T)} \\
  &= \ip{(D_{0+}^\alpha + \lambda)(\Pi_{\tau,p}^\lambda y - Q_{\tau,p} y)}{G_\lambda^{m,t_*}}_{{}^0 H^{\alpha/2}(0,T)} \\
  &= \ip{(D_{0+}^\alpha + \lambda)(y - Q_{\tau,p} y)}{G_\lambda^{m,t_*}}_{{}^0 H^{\alpha/2}(0,T)} \\
  &= \ip{(I - Q_{\tau,p}) y}{(D_{t_m-}^\alpha + \lambda) G_\lambda^{m,t_*}}_{(0,t_m)}.
\end{align*}
On each cell, $(I-Q_{\tau,p})y$ is orthogonal to every polynomial of degree at most $p$. In particular, the term containing $\lambda G_\lambda^{m,t_*}$ vanishes. We may also subtract $Q_{\tau,p}D_{t_m-}^\alpha G_\lambda^{m,t_*}$ from the fractional derivative without changing the integral. This proves \eqref{eq:duality_id}. All pairings are well defined since $y\in {}_0H^{\alpha/2}(0,T)\hookrightarrow L^{2/(1-\alpha)}(0,T)$ and $D_{t_m-}^\alpha G_\lambda^{m,t_*}\in L^{2/(1+\alpha)}(0,t_m)$.

Set $\psi=(I-Q_{\tau,p})D_{t_m-}^\alpha G_\lambda^{m,t_*}\in L^1(0,t_m)$. The right-hand side of \eqref{eq:duality_id} equals $\ip{y}{\psi}_{(0,t_m)}$ by the same orthogonality. Its absolute value is at most $\norm{y}_{L^\infty(0,t_m)}\norm{\psi}_{L^1(0,t_m)}$. For the reverse inequality in \eqref{eq:exact_opnorm}, we may assume $\psi\not\equiv0$. Choose $y_\varepsilon\in C_c^\infty((0,t_m))$ with $\norm{y_\varepsilon}_{L^\infty(0,t_m)}=1$ and $y_\varepsilon\to\operatorname{sgn}(\psi)$ almost everywhere. Dominated convergence gives $\ip{y_\varepsilon}{\psi}_{(0,t_m)}\to\norm{\psi}_{L^1(0,t_m)}$.
\end{proof}

\begin{corollary}\label{cor:quasi_opt}
Set $S_{m,p}^*(\lambda) := \max_{1 \le k \le m} \sup_{t_* \in [t_{k-1}, t_k]} S_{k,p}(\lambda; t_*)$. For any $\lambda \ge 0$ and $y \in {}_0 H^{\alpha/2}(0,T) \cap L^\infty(0,t_m)$,
\begin{equation}\label{eq:two_sided}
  \inf_{w \in \cW_{\tau,p}} \norm{y - w}_{L^\infty(0,t_m)}
  \le \norm{y - \Pi_{\tau,p}^\lambda y}_{L^\infty(0,t_m)}
  \le (1 + \kappa_p)\big(1 + S_{m,p}^*(\lambda)\big) \inf_{w \in \cW_{\tau,p}} \norm{y - w}_{L^\infty(0,t_m)}.
\end{equation}
Let $u\in {}_0 H^{\alpha/2}(0,T; X) \cap L^2(0,T; D(A^{1/2}))$ solve \eqref{eq:model} and let $U$ solve \eqref{eq:dGp}. If $\Lambda_{m,p}:=1+\sup_{\lambda>0}S_{m,p}^*(\lambda)<\infty$, then the following estimate holds whenever its right-hand side is finite:
\begin{equation}\label{eq:X_reduction}
  \norm{u - U}_{L^\infty(0,t_m; X)} \le \Lambda_{m,p} \left( \sum_{n=0}^\infty \norm{(I - Q_{\tau,p}) u^n}_{L^\infty(0,t_m)}^2 \right)^{1/2}.
\end{equation}
\end{corollary}

\begin{proof}
By \eqref{eq:duality_id} and the triangle inequality,
\[
 \norm{y-\Pi_{\tau,p}^\lambda y}_{L^\infty(0,t_m)}
 \le \big(1+S_{m,p}^*(\lambda)\big)\norm{(I-Q_{\tau,p})y}_{L^\infty(0,t_m)}.
\]
Now \eqref{eq:Lebesgue_Q} gives \eqref{eq:two_sided}. If the right-hand side of \eqref{eq:X_reduction} is finite, each $u^n$ belongs to $L^\infty(0,t_m)$. We apply the preceding bound to each $u^n$ and use Parseval's identity at almost every $t\in(0,t_m)$. Taking the essential supremum in time gives \eqref{eq:X_reduction}.
\end{proof}

\subsection{Comparison with the continuous Green's function}
For $p\ge1$, we estimate the contribution of $I_m$ to $S_{m,p}(\lambda;t_*)$ separately. Coercivity gives an upper bound for $\norm{G_\lambda^{m,t_*}}_{L^\infty(I_m)}$ of the form $C_{\alpha,p}(\tau_m^{1-\alpha}+\lambda\tau_m)^{-1}$. This suffices to bound the contribution of $I_m$ on any grid. To treat the earlier cells, we introduce the continuous Green's function with the same source. We set $g_\lambda^{m,t_*}=0$ on $(t_m,T)$ and define
\begin{equation}\label{eq:cont_Green}
  g_\lambda^{m,t_*}(t) := \int_{\max(t, t_{m-1})}^{t_m} (s - t)^{\alpha - 1} E_{\alpha,\alpha}\big(-\lambda(s - t)^\alpha\big)\,\delta_{m,t_*}(s)\,\mathrm{d}s, \qquad 0 \le t \le t_m.
\end{equation}
Fubini's theorem gives
\[
 (D_{t_m-}^{\alpha-1}g_\lambda^{m,t_*})(t)
 =\int_{\max(t,t_{m-1})}^{t_m} E_{\alpha,1}(-\lambda(s-t)^\alpha)\delta_{m,t_*}(s)\,\mathrm{d}s.
\]
This integral belongs to $W^{1,\infty}(0,t_m)$ and vanishes at $t_m$. Differentiating it gives $(D_{t_m-}^\alpha+\lambda)g_\lambda^{m,t_*}=\delta_{m,t_*}\chi_{I_m}$ almost everywhere on $(0,t_m)$. Since $g_\lambda^{m,t_*}$ is $\alpha$-H\"older continuous on $[0,t_m]$ and vanishes at $t_m$, its zero extension belongs to ${}^0H^{\alpha/2}(0,T)$. The next proposition bounds the contribution of $I_m$ directly and splits off the continuous Green's function on $(0,t_m)$, reducing the remaining analysis to the error $G_\lambda^{m,t_*}-g_\lambda^{m,t_*}$.

\begin{proposition}\label{prop:Green_struct}
Let $\cT_\tau$ be any partition. Fix $0<\alpha<1$, $p\in\N$, $\lambda\ge0$, $1\le m\le J$, and $t_*\in[t_{m-1},t_m]$.
\begin{enumerate}
  \item[\textup{(i)}] $\norm{(I - Q_{\tau,p}) D_{t_m-}^\alpha G_\lambda^{m,t_*}}_{L^1(I_m)} \le \frac{C_{\alpha,p}}{1 + \lambda\tau_m^\alpha}$ independently of $\cT_\tau$, $m$, $t_*$, and $\lambda$.
  \item[\textup{(ii)}] On $(0, t_m)$,
  \begin{equation}\label{eq:cont_split}
    (I - Q_{\tau,p}) D_{t_m-}^\alpha G_\lambda^{m,t_*} = -\lambda (I - Q_{\tau,p}) g_\lambda^{m,t_*} + (I - Q_{\tau,p}) D_{t_m-}^\alpha\big(G_\lambda^{m,t_*} - g_\lambda^{m,t_*}\big),
  \end{equation}
  where $\norm{\lambda (I - Q_{\tau,p}) g_\lambda^{m,t_*}}_{L^1(0,t_m)} \le (1 + \kappa_p)(p + 1)^2$ independently of $\cT_\tau$, $m$, $t_*$, and $\lambda$.
\end{enumerate}
\end{proposition}

\begin{proof}
Write $G=G_\lambda^{m,t_*}$, $g=g_\lambda^{m,t_*}$, $Q=Q_{\tau,p}$, and $h=\tau_m$.

(i) Set $M=\norm{G}_{L^\infty(I_m)}$ and $\widehat G(x)=G(t_m-hx)$ for $0<x<1$. On $I_m$ the right-sided derivative depends only on $G|_{I_m}$. Thus, for $\beta=\alpha/2$ or $\alpha$,
\[
  (D_{t_m-}^{\beta}G)(t_m-hx)=h^{-\beta}(D_{0+}^{\beta}\widehat G)(x).
\]
The polynomial inverse inequality on $(0,1)$ and \eqref{eq:frac_Hardy} give
\[
  M \le C_p\norm{\widehat G}_{L^2(0,1)}
  \le C_{\alpha,p}\norm{D_{0+}^{\alpha/2}\widehat G}_{L^2(0,1)}.
\]
We scale these estimates back to $I_m$ and test \eqref{eq:Green_def} with $w=G$. Lemma~\ref{lem:frac_op}(i)--(ii) then gives
\[
\begin{aligned}
 (h^{1-\alpha}+\lambda h)M^2
 &\le C_{\alpha,p}\Bigl(\norm{D_{t_m-}^{\alpha/2}G}_{L^2(0,t_m)}^2
                  +\lambda\norm{G}_{L^2(0,t_m)}^2\Bigr)\\
 &\le C_{\alpha,p}(G|_{I_m})(t_*)\le C_{\alpha,p}M.
\end{aligned}
\]
Hence $M\le C_{\alpha,p}/(h^{1-\alpha}+\lambda h)$. Since $D_{0+}^{\alpha}$ maps the finite-dimensional space $\cP_p(0,1)$ into $L^1(0,1)$, we have $\norm{D_{0+}^{\alpha}\widehat G}_{L^1(0,1)}\le C_{\alpha,p}M$. The $L^1$-stability of $Q$ now gives
\[
 \norm{(I-Q)D_{t_m-}^\alpha G}_{L^1(I_m)}
 \le (1+\kappa_p)h^{1-\alpha}\norm{D_{0+}^\alpha\widehat G}_{L^1(0,1)}
 \le \frac{C_{\alpha,p}}{1+\lambda h^\alpha}.
\]

(ii) The projection $Q$ reproduces $\delta_{m,t_*}\chi_{I_m}$. Applying $I-Q$ to the equation for $g$ gives $(I-Q)D_{t_m-}^\alpha g=-\lambda(I-Q)g$. Substituting $G=g+(G-g)$ yields \eqref{eq:cont_split}. For $\lambda=0$ the reaction term vanishes. For $\lambda>0$, the kernel $k_\lambda$ is nonnegative and satisfies $\lambda k_\lambda(z)=-\frac{\mathrm d}{\mathrm dz}E_{\alpha,1}(-\lambda z^\alpha)$. Applying Fubini's theorem to \eqref{eq:cont_Green} gives
\[
\begin{aligned}
 \lambda\norm{g}_{L^1(0,t_m)}
 &\le \int_{I_m}\abs{\delta_{m,t_*}(s)}
        \int_0^s\lambda k_\lambda(s-t)\,\mathrm{d}t\,\mathrm{d}s\\
 &= \int_{I_m}\abs{\delta_{m,t_*}(s)}
        \bigl(1-E_{\alpha,1}(-\lambda s^\alpha)\bigr)\,\mathrm{d}s
 \le \norm{\delta_{m,t_*}}_{L^1(I_m)}.
\end{aligned}
\]
The $L^1$ stability of $Q$ and the bound on $\delta_{m,t_*}$ in \eqref{eq:delta_prop} now give
\[
 \norm{\lambda(I-Q)g}_{L^1(0,t_m)}
 \le (1+\kappa_p)\lambda\norm{g}_{L^1(0,t_m)}
 \le (1+\kappa_p)(p+1)^2.\qedhere
\]
\end{proof}

\section{Uniform \texorpdfstring{$L^1$}{L1}-Stability}\label{sec:stability}
By Corollary~\ref{cor:quasi_opt}, it remains to bound $S_{m,p}(\lambda;t_*)$ in \eqref{eq:Smp_def} independently of the number of steps, the evaluation point, and $\lambda$. We first state the conditions on the time steps.

\subsection{Mesh regularity assumptions and stability theorem}
\begin{assumption}\label{ass:mesh_reg}
There exist constants $C_0 \ge 1$, $\rho \ge 1$, $c_\star \in (0,1]$, and $C_\star \ge 1$ independent of $J$ such that the partition $\cT_\tau : 0 = t_0 < t_1 < \dots < t_J = T$ satisfies:
\begin{enumerate}
  \item[\textup{(M1)}] $\tau_i \le C_0 \tau_k$ for all $1 \le i \le k \le J$;
  \item[\textup{(M2)}] $\rho^{-1} \le \frac{\tau_{i+1}}{\tau_i} \le \rho$ for all $1 \le i \le J - 1$;
  \item[\textup{(M3)}] for all $1 \le m \le J$, $\tau_i \ge c_\star \tau_m$ whenever $I_i \cap [t_m/2, t_m] \ne \emptyset$, and $\tau_m \le C_\star \frac{t_m}{m}$.
\end{enumerate}
\end{assumption}

Condition~(M1) allows a step to be smaller than an earlier one, but only by a fixed factor. Condition~(M2) compares neighboring steps. It allows the ratio $\tau_{\max}/\tau_{\min}$ to grow with $J$, as it does on graded grids with $\sigma>1$. Together, (M1) and (M3) make all steps whose cells meet $[t_m/2,t_m]$ comparable to $\tau_m$. Condition~(M3) also bounds $\tau_m$ by a fixed multiple of the average step $t_m/m$.

\begin{proposition}\label{prop:three_meshes}
The following grids satisfy Assumption~\textup{\ref{ass:mesh_reg}} uniformly in $J$ and $T$:
\begin{enumerate}
  \item[\textup{(i)}] Uniform and quasi-uniform grids ($\tau_{\max}/\tau_{\min} \le \rho_0$): $C_0 = \rho = C_\star = \rho_0$, $c_\star = \rho_0^{-1}$.
  \item[\textup{(ii)}] Power-graded grids ($t_j = (j/J)^\sigma T$, $\sigma \ge 1$): $C_0 = 1$, $\rho = \max\{1, 2^\sigma - 1\}$, $C_\star = \sigma$, $c_\star = \frac{1}{2\sigma}$.
  \item[\textup{(iii)}] Locally perturbed grids ($c_- \Delta t_j^{\mathrm{grad}} \le \tau_j \le c_+ \Delta t_j^{\mathrm{grad}}$ with $0 < c_- \le c_+$, where $\Delta t_j^{\mathrm{grad}} := [(j/J)^\sigma - ((j-1)/J)^\sigma] T$, $\sigma \ge 1$): constants depend only on $(\sigma, c_+/c_-)$.
\end{enumerate}
\end{proposition}

\begin{proof}
Part~(i) is immediate. For (ii)--(iii), write $\Delta_j := \Delta t_j^{\mathrm{grad}}$. We use
\[
  j^{\sigma-1} \le j^\sigma-(j-1)^\sigma \le \sigma j^{\sigma-1},
\]
where the first inequality follows from $1-(1-x)^\sigma \ge x$ with $x=1/j$, and the second from the mean value theorem. In particular,
\begin{equation}\label{eq:graded_step_ratio}
  \frac{\Delta_i}{\Delta_m} \ge \frac1\sigma\left(\frac im\right)^{\sigma-1}
  \qquad (1 \le i \le m).
\end{equation}

For (ii), convexity of $x^\sigma$ gives $\tau_1\le\cdots\le\tau_J$, so $C_0=1$. To compare consecutive steps, note that the function
\[
 F(u)=(2^\sigma-1)\big(1-(1-u)^\sigma\big)-\big((1+u)^\sigma-1\big)
\]
is concave on $[0,1]$ and vanishes at both endpoints. Hence $F(1/i)\ge0$, which gives $\tau_{i+1}\le(2^\sigma-1)\tau_i$ for $1\le i<J$. The upper step-size inequality above gives $\tau_m \le \sigma t_m/m$, so $C_\star=\sigma$. If $I_i \cap [t_m/2,t_m] \ne \emptyset$, then $t_i \ge t_m/2$, hence $i \ge 2^{-1/\sigma}m$, and \eqref{eq:graded_step_ratio} yields
\[
  \frac{\tau_i}{\tau_m}=\frac{\Delta_i}{\Delta_m}
  \ge \frac1{\sigma 2^{1-1/\sigma}} \ge \frac1{2\sigma},
\]
which gives $c_\star=1/(2\sigma)$.

For (iii), with $t_m^{\mathrm{grad}} := (m/J)^\sigma T$, the step bounds give $c_-t_m^{\mathrm{grad}} \le t_m \le c_+t_m^{\mathrm{grad}}$, and hence $C_0=c_+/c_-$ and $\rho=(c_+/c_-)\max\{1,2^\sigma-1\}$. Moreover,
\[
  \tau_m \le c_+\Delta_m \le \sigma c_+\frac{t_m^{\mathrm{grad}}}{m}
  \le \sigma\frac{c_+}{c_-}\frac{t_m}{m},
\]
so $C_\star=\sigma c_+/c_-$. If $I_i \cap [t_m/2,t_m] \ne \emptyset$, then
\[
  c_+t_i^{\mathrm{grad}} \ge t_i \ge \frac{t_m}{2}
  \ge \frac{c_-}{2}t_m^{\mathrm{grad}},
\]
so $i \ge a^{1/\sigma}m$ with $a:=c_-/(2c_+)$. Therefore,
\[
  \frac{\tau_i}{\tau_m}
  \ge \frac{c_-}{c_+}\frac{\Delta_i}{\Delta_m}
  \ge \frac{c_-}{\sigma c_+}\left(\frac im\right)^{\sigma-1}
  \ge \frac{c_-}{\sigma c_+}a^{1-1/\sigma},
\]
which gives $c_\star=\frac{c_-}{\sigma c_+}(\frac{c_-}{2c_+})^{1-1/\sigma}$.
\end{proof}

\begin{theorem}\label{thm:stab_dgp}
Let $0 < \alpha < 1$, $p \in \N$, and suppose $\cT_\tau$ satisfies Assumption~\textup{\ref{ass:mesh_reg}}. Then there exists a constant $C_{\alpha,p,\mathrm{mesh}} > 0$ depending only on $\alpha$, $p$, and $(C_0, \rho, c_\star, C_\star)$, independent of $J$, $m$, $T$, $t_* \in [t_{m-1}, t_m]$, and $\lambda \ge 0$, such that
\begin{equation}\label{eq:Smp_unif_bound}
  \sup_{1 \le m \le J}\, \sup_{t_* \in [t_{m-1}, t_m]}\, \sup_{\lambda \ge 0} S_{m,p}(\lambda; t_*) \le C_{\alpha,p,\mathrm{mesh}} < \infty.
\end{equation}
\end{theorem}

\begin{remark}\label{rem:sharp_threshold}
\textup{(i)} Geometrically shrinking grids $\tau_j\propto q^j$ with $0<q<1$ violate (M1). In Figure~\ref{fig:growth}, $S_{J,p}(0;T^-)$ grows with $J$ most rapidly for $p=0$. For $p=1,2$, the increase is easier to see when $q$ is small.

\textup{(ii)} The proof of Lemma~\ref{lem:ML_duality} uses $\alpha/2<1/2$ in Schur's test. The resulting factor $2/(1-\alpha)$ diverges as $\alpha\to1^-$. Thus the argument does not give a uniform estimate in this limit.
\end{remark}

\subsection{The case \texorpdfstring{$p = 0$}{p = 0}}\label{subsec:tools_p0}
For piecewise constants ($p = 0$), $G_\lambda^{m,t_*}$ is positive and strictly increasing across cells, so $S_{m,0}(\lambda; t_*)$ can be bounded directly by telescoping under condition~(M1) alone.

\begin{lemma}\label{lem:base_p0}
Under Assumption~\textup{\ref{ass:mesh_reg}(M1)}, for all $0 < \alpha < 1$, $1 \le m \le J$, $t_* \in [t_{m-1}, t_m]$, and $\lambda \ge 0$,
\begin{equation}\label{eq:S0_exp}
  S_{m,0}(\lambda; t_*) < \frac{\big(2 + C_0(1 - \alpha)\big)(1 + C_0^{1-\alpha})}{1 + \lambda\Gamma(2 - \alpha)\tau_m^\alpha} \le \big(2 + C_0(1 - \alpha)\big)(1 + C_0^{1-\alpha}).
\end{equation}
\end{lemma}

\begin{proof}
Set $G_j := G_\lambda^{m,t_*}|_{I_j}$ ($G_{m+1} := 0$) and $d_{i,k} := \frac{1}{\Gamma(1-\alpha)}\int_{I_i}(t_k - t)^{-\alpha}\,\mathrm{d}t$ for $1 \le i \le k \le m$. Testing \eqref{eq:Green_def} with $\chi_{I_m}$ and $\chi_{I_i}$ ($i<m$) gives, respectively, $G_m = [\tau_m^{1-\alpha}/\Gamma(2-\alpha) + \lambda\tau_m]^{-1} > 0$ and
\begin{equation}\label{eq:p0_recurrence}
  (d_{i,i} + \lambda\tau_i) G_i
  = \sum_{k=i}^{m-1}(d_{i,k} - d_{i,k+1}) G_{k+1}.
\end{equation}
Since $d_{i,k} > d_{i,k+1} > 0$, backward induction gives $G_i > 0$. Rearranging \eqref{eq:p0_recurrence} yields
\begin{equation}\label{eq:p0_difference}
  (d_{i,i} + \lambda\tau_i)(G_{i+1} - G_i)
  = d_{i,m}G_m + \lambda\tau_iG_{i+1}
  - \sum_{\ell=i+1}^{m-1}d_{i,\ell}(G_{\ell+1} - G_\ell).
\end{equation}

At $i=m-1$, the sum is empty, so $G_{m-1}<G_m$. For $1\le i\le m-2$, we use
\begin{equation}\label{eq:p0_ratios}
  \frac{d_{i,\ell}}{d_{i+1,\ell}}
  < \frac{d_{i,m}}{d_{i+1,m}}
  < \frac{\tau_i}{\tau_{i+1}},
  \qquad i+1 \le \ell < m.
\end{equation}
Indeed, for any $s_1 \in I_i$ and $s_2 \in I_{i+1}$ we have $s_1 < t_i < s_2 < t_\ell < t_m$, so the function $x \mapsto (x-s_1)^{-\alpha}/(x-s_2)^{-\alpha} = [1 - (s_2-s_1)/(x-s_1)]^\alpha$ is strictly increasing on $(s_2, \infty)$ with limit $1$ as $x \to \infty$. On $I_i \times I_{i+1}$, this gives $(t_m-s_1)^{-\alpha} < (t_m-s_2)^{-\alpha}$ and
\[
  (t_\ell-s_1)^{-\alpha}(t_m-s_2)^{-\alpha} < (t_m-s_1)^{-\alpha}(t_\ell-s_2)^{-\alpha}.
\]
Since $(t_\ell-s_2)^{-\alpha}$ is integrable on $I_{i+1}$ even when $\ell = i+1$ ($\alpha < 1$), integrating over $I_i \times I_{i+1}$ yields $d_{i,\ell} d_{i+1,m} < d_{i,m} d_{i+1,\ell}$ and $\tau_{i+1} d_{i,m} < \tau_i d_{i+1,m}$, which is \eqref{eq:p0_ratios} (cf.\ \cite[Lemmas~B.2--B.3]{LiWangXie2020}).

Assume $G_{\ell+1}>G_\ell$ for $\ell\ge i+1$. Rewriting \eqref{eq:p0_recurrence} at $i+1$ and applying \eqref{eq:p0_ratios} give
\begin{align*}
  \sum_{\ell=i+1}^{m-1}d_{i+1,\ell}(G_{\ell+1}-G_\ell)
  &= d_{i+1,m}G_m+\lambda\tau_{i+1}G_{i+1},\\
  \sum_{\ell=i+1}^{m-1}d_{i,\ell}(G_{\ell+1}-G_\ell)
  &< d_{i,m}G_m+\frac{d_{i,m}}{d_{i+1,m}}\lambda\tau_{i+1}G_{i+1}.
\end{align*}
Substitution into \eqref{eq:p0_difference} yields
\[
  (d_{i,i}+\lambda\tau_i)(G_{i+1}-G_i)
  >\lambda\left(\tau_i-\frac{d_{i,m}}{d_{i+1,m}}\tau_{i+1}\right)G_{i+1}\ge 0,
\]
so backward induction proves $0<G_1<\dots<G_m$.

Finally,
\[
  (D_{t_m-}^\alpha G_\lambda^{m,t_*})(t)
  =\sum_{k=1}^m(G_k-G_{k+1})\frac{(t_k-t)_+^{-\alpha}}{\Gamma(1-\alpha)}.
\]
For fixed $k$, the integral over $I_k$ is less than $2\tau_k^{1-\alpha}/\Gamma(2-\alpha)$. On earlier cells, the monotonicity of the kernel and $\tau_j\le C_0\tau_k$ give
\[
  \frac{1}{\Gamma(1-\alpha)}\sum_{j=1}^k\norm{(I-Q_{\tau,0})(t_k-t)^{-\alpha}}_{L^1(I_j)}
  <\frac{2\tau_k^{1-\alpha}}{\Gamma(2-\alpha)}
  +\frac{C_0\tau_k(\tau_k^{-\alpha}-t_k^{-\alpha})}{\Gamma(1-\alpha)}
  <\frac{2+C_0(1-\alpha)}{\Gamma(2-\alpha)}\tau_k^{1-\alpha}.
\]
We multiply this bound by $\abs{G_k-G_{k+1}}$ and sum over $1\le k\le m$. Using $\tau_k\le C_0\tau_m$ and $\sum_{k=1}^{m-1}(G_{k+1}-G_k)<G_m$ then yields
\begin{align*}
  S_{m,0}(\lambda;t_*)
  &<\frac{2+C_0(1-\alpha)}{\Gamma(2-\alpha)}
  \left(C_0^{1-\alpha}\tau_m^{1-\alpha}\sum_{k=1}^{m-1}(G_{k+1}-G_k)+\tau_m^{1-\alpha}G_m\right)\\
  &<\frac{(2+C_0(1-\alpha))(1+C_0^{1-\alpha})}{\Gamma(2-\alpha)}\tau_m^{1-\alpha}G_m
  =\frac{(2+C_0(1-\alpha))(1+C_0^{1-\alpha})}{1+\lambda\Gamma(2-\alpha)\tau_m^\alpha},
\end{align*}
which proves \eqref{eq:S0_exp}.
\end{proof}

\subsection{Reversing time and estimating the Green's function error}\label{subsec:L1_to_energy}
Fix $p\ge1$, $1\le m\le J$, $t_*\in[t_{m-1},t_m]$, and $\lambda\ge0$. We reverse time by setting $s=t_m-t$. The source then lies in the first cell, and $D_{t_m-}^\alpha$ becomes $D_{0+}^\alpha$. In the new variable the nodes are $s_k=t_m-t_{m-k}$ for $0\le k\le m$, so $0=s_0<s_1<\cdots<s_m=t_m$. We denote this partition by $\widetilde{\cT}_\tau$. The cell $\tilde I_k=(s_{k-1},s_k)$ corresponds to $I_{m+1-k}$ and has length $\tilde\tau_k=s_k-s_{k-1}=\tau_{m+1-k}$. In particular, $s_1=\tau_m$. Conditions~(M1) and~(M2) give
\begin{equation}\label{eq:rev_mesh}
  \tilde{\tau}_k \le C_0 \tilde{\tau}_j \quad (1 \le j \le k \le m), \qquad
  \rho^{-1} \le \frac{\tilde{\tau}_{k+1}}{\tilde{\tau}_k} \le \rho \quad (1 \le k \le m - 1),
\end{equation}
and hence $\tilde{\tau}_k \le C_0 s_1$. The broken spaces $H^1(\widetilde{\cT}_\tau)$ and $\widetilde{\cW}_{\tau,q}$, the cellwise derivative $v'$, and the jumps $\jump{v}_{k-1}$ are defined analogously to those on $\cT_\tau$. Let $\widetilde{Q}_{\tau,p}$ be the cellwise $L^2$-projection onto $\widetilde{\cW}_{\tau,p}$. Lemma~\ref{lem:frac_tools} then applies directly on $(0,s_m)$ with the partition $\widetilde{\cT}_\tau$. Set $G(s) := G_\lambda^{m,t_*}(t_m - s)$, $g(s) := g_\lambda^{m,t_*}(t_m - s)$, and $\tilde{\delta}_{1,s_*}(s) := \delta_{m,t_*}(t_m - s)$, where $s_* := t_m - t_* \in [0, s_1]$. Then $(D_{0+}^\alpha + \lambda) g = \tilde{\delta}_{1,s_*}\chi_{\tilde{I}_1}$ and
\begin{equation}\label{eq:rev_g}
  g(s) = \int_0^{\min(s, s_1)} (s - \zeta)^{\alpha - 1} E_{\alpha,\alpha}\big(-\lambda(s - \zeta)^\alpha\big)\,\tilde{\delta}_{1,s_*}(\zeta)\,\mathrm{d}\zeta, \qquad 0 < s \le s_m.
\end{equation}
With $e_G := G - g$, $\theta := G - \widetilde{Q}_{\tau,p} g \in \widetilde{\cW}_{\tau,p}$, and $\eta := (I - \widetilde{Q}_{\tau,p}) g$, we have $e_G = \theta - \eta$ and
\begin{equation}\label{eq:eG_orth}
  \ip{(D_{0+}^\alpha + \lambda) e_G}{w}_{(0, s_m)} = 0 \quad \forall\, w \in \widetilde{\cW}_{\tau,p}, \qquad (I - \widetilde{Q}_{\tau,p}) e_G = -\eta.
\end{equation}

The next proposition reduces the estimate of $S_{m,p}$ to two bounds, one for the projection error $\eta$ and one for the discrete function $\theta$. To estimate $\theta$, we use the weight $s+R$ with $R=\gamma s_1$. This weight stays positive on the first cell and increases with the distance from the source.

\begin{proposition}\label{prop:L1_to_energy}
Under Assumption~\textup{\ref{ass:mesh_reg}}, for any $p \in \N$ and any shift $R := \gamma s_1$ with $\gamma \ge 2 C_0$,
\begin{equation}\label{eq:L1_to_energy}
  S_{m,p}(\lambda; t_*) \le C_{\alpha,p} + (1 + \kappa_p)\norm{D_{0+}^\alpha \eta}_{L^1(s_1, s_m)} + C_{\alpha,p,\mathrm{mesh}}\, s_1^{-\frac{1+\alpha}{2}} \norm[\big]{D_{0+}^{\alpha/2}\big((s + R)\theta\big)}_{L^2(0, s_m)},
\end{equation}
where $C_{\alpha,p,\mathrm{mesh}} > 0$ depends only on $\alpha$, $p$, and the mesh constants in Assumption~\textup{\ref{ass:mesh_reg}}, and is independent of $\gamma \ge 2 C_0$.
\end{proposition}

\begin{proof}
We split the integral defining $S_{m,p}$ at $s_1$. Proposition~\ref{prop:Green_struct}\textup{(i)}--\textup{(ii)} and $e_G=\theta-\eta$ give
\[
 S_{m,p}(\lambda;t_*)\le C_{\alpha,p}
 +(1+\kappa_p)\norm{D_{0+}^\alpha\eta}_{L^1(s_1,s_m)}
 +\norm{(I-\widetilde Q_{\tau,p})D_{0+}^\alpha\theta}_{L^1(0,s_m)}.
\]
To estimate the last term, write $H=\chi_{(0,\infty)}$ and express $\theta$ in terms of its jumps and cellwise derivatives,
\[
 \theta(s)=\sum_{j=1}^m\jump{\theta}_{j-1}H(s-s_{j-1})
 +\sum_{j=1}^m\int_{s_{j-1}}^{s_j}\theta'(\zeta)H(s-\zeta)\,\mathrm d\zeta .
\]
Since $(D_{0+}^\alpha H(\cdot-\zeta))(s)=(s-\zeta)_+^{-\alpha}/\Gamma(1-\alpha)$, we obtain
\[
  \norm{(I - \widetilde{Q}_{\tau,p}) D_{0+}^\alpha \theta}_{L^1(0, s_m)} \le \sum_{j=1}^m \abs{\jump{\theta}_{j-1}}\,\Psi(s_{j-1}) + \sum_{j=1}^m \int_{s_{j-1}}^{s_j} \abs{\theta'(\zeta)}\,\Psi(\zeta)\,\mathrm{d}\zeta,
\]
where $\Psi(\zeta) := \frac{1}{\Gamma(1-\alpha)}\sum_{k=j}^m \norm{(I - \widetilde{Q}_{\tau,p})(s - \zeta)_+^{-\alpha}}_{L^1(\tilde{I}_k)}$ for $\zeta \in [s_{j-1}, s_j]$. Cells $k \in \{j, j+1\}$ contribute at most $C_{\alpha,p,\rho}\tilde{\tau}_j^{1-\alpha}$ by direct integration. For $k \ge j + 2$, telescoping together with $I - \widetilde{Q}_{\tau,p} = (I - \widetilde{Q}_{\tau,p})(I - \widetilde{Q}_{\tau,0})$, monotonicity of $(s - \zeta)^{-\alpha}$, and $\tilde{\tau}_k \le C_0\tilde{\tau}_j$ gives
\[
  \sum_{k=j+2}^m \norm{(I - \widetilde{Q}_{\tau,p})(s - \zeta)^{-\alpha}}_{L^1(\tilde{I}_k)}
  \le (1 + \kappa_p) C_0 \tilde{\tau}_j (s_{j+1} - \zeta)^{-\alpha}
  \le (1 + \kappa_p) C_0 \rho^\alpha \tilde{\tau}_j^{1-\alpha},
\]
so $\Psi(\zeta) \le C_{\alpha,p,C_0,\rho}\tilde{\tau}_j^{1-\alpha}$ and hence
\begin{equation}\label{eq:Smp_jump_slope}
  \norm{(I - \widetilde{Q}_{\tau,p}) D_{0+}^\alpha \theta}_{L^1(0, s_m)}
  \le C_{\alpha,p,C_0,\rho}\sum_{j=1}^m \tilde{\tau}_j^{1-\alpha}\Big(\abs{\jump{\theta}_{j-1}} + \tilde{\tau}_j \norm{\theta'}_{L^\infty(\tilde{I}_j)}\Big).
\end{equation}

Next, set $\widetilde{\theta}_1 := (s + R)\theta \in \widetilde{\cW}_{\tau,p+1}$. Since $\tilde{\tau}_j \le C_0 s_1 \le \frac{1}{2} R \le \frac{1}{2}(s_{j-1} + R)$, we have $s_j + R \le 2(s_{j-1} + R)$ and $s \le s_j \le s_{j-1} + R$ on $\tilde{I}_j$. The jumps therefore satisfy $(s_j+R)\abs{\jump{\theta}_{j-1}}\le2\abs{\jump{\widetilde{\theta}_1}_{j-1}}$. Differentiating $\theta=\widetilde{\theta}_1/(s+R)$ on $\tilde I_j$ gives
\[
 (s_j+R)\tilde\tau_j\norm{\theta'}_{L^\infty(\tilde I_j)}
 \le 2\tilde\tau_j\norm{\widetilde{\theta}_1'}_{L^\infty(\tilde I_j)}
 +\frac{2\tilde\tau_j}{s_{j-1}+R}\norm{\widetilde{\theta}_1}_{L^\infty(\tilde I_j)}.
\]
Applying Lemma~\ref{lem:frac_tools}(i),~(iii) ($q = p + 1$) together with the polynomial inverse bound $\norm{\widetilde{\theta}_1}_{L^\infty(\tilde{I}_j)}^2 \le \frac{(p+2)^2}{\tilde{\tau}_j}\norm{\widetilde{\theta}_1}_{L^2(\tilde{I}_j)}^2$ and $\frac{\tilde{\tau}_j^{2-\alpha}}{(s_{j-1}+R)^2} \le (s_{j-1}+R)^{-\alpha} \le s^{-\alpha}$ on $\tilde{I}_j$ yields
\begin{equation}\label{eq:w_jump_slope}
  \sum_{j=1}^m \tilde{\tau}_j^{1-\alpha}(s_j + R)^2\Big(\abs{\jump{\theta}_{j-1}}^2 + \tilde{\tau}_j^2\norm{\theta'}_{L^\infty(\tilde{I}_j)}^2\Big) \le C_{\alpha,p,\rho}\norm{D_{0+}^{\alpha/2}\widetilde{\theta}_1}_{L^2(0, s_m)}^2.
\end{equation}

Finally, by the Cauchy--Schwarz inequality and \eqref{eq:w_jump_slope}, the right-hand side of \eqref{eq:Smp_jump_slope} is bounded by $C_{\alpha,p,C_0,\rho}\,\Sigma_m^{1/2}\norm{D_{0+}^{\alpha/2}\widetilde{\theta}_1}_{L^2(0,s_m)}$, where $\Sigma_m := \sum_{j=1}^m \tilde{\tau}_j^{1-\alpha}(s_j + R)^{-2}$. We estimate $\Sigma_m$ separately on the two halves of the interval. Let $j_* := \max\{1 \le j \le m : s_{j-1} < s_m/2\}$. For $1 \le j \le j_*$, we have $t_{m+1-j} = t_m - s_{j-1} > t_m/2$, so $I_{m+1-j} \cap [t_m/2, t_m] \ne \emptyset$ and Assumption~\ref{ass:mesh_reg}(M3) gives $\tilde{\tau}_j \ge c_\star s_1$. Since $R = \gamma s_1 \ge s_1$, telescoping over $1 \le j \le j_*$ yields
\begin{align*}
  \sum_{s_{j-1} < s_m/2} \frac{\tilde{\tau}_j^{1-\alpha}}{(s_j + R)^2}
  &\le c_\star^{-\alpha} s_1^{-\alpha} \sum_{j=1}^{j_*} \frac{\tilde{\tau}_j}{(s_{j-1} + R)(s_j + R)} \\
  &= c_\star^{-\alpha} s_1^{-\alpha}\left(\frac{1}{R} - \frac{1}{s_{j_*} + R}\right)
   \le c_\star^{-\alpha} s_1^{-1-\alpha}.
\end{align*}
For the remaining terms with $s_{j-1} \ge s_m/2$, we have $s_j + R > s_m/2$; H\"older's inequality (with exponents $1/(1-\alpha)$ and $1/\alpha$) together with $s_m/m = t_m/m \ge C_\star^{-1}\tau_m = C_\star^{-1} s_1$ gives
\[
  \sum_{s_{j-1} \ge s_m/2} \frac{\tilde{\tau}_j^{1-\alpha}}{(s_j + R)^2}
  \le \frac{4}{s_m^2}\left(\sum_{j=1}^m \tilde{\tau}_j\right)^{1-\alpha} m^\alpha
  = \frac{4}{m}\left(\frac{s_m}{m}\right)^{-1-\alpha}
  \le 4 C_\star^{1+\alpha} s_1^{-1-\alpha}.
\]
Hence $\Sigma_m^{1/2} \le (c_\star^{-\alpha} + 4 C_\star^{1+\alpha})^{1/2} s_1^{-(1+\alpha)/2}$, establishing \eqref{eq:L1_to_energy}.
\end{proof}

By Proposition~\ref{prop:L1_to_energy}, proving Theorem~\ref{thm:stab_dgp} for $p \ge 1$ reduces to establishing the two uniform bounds
\begin{equation}\label{eq:two_targets}
  \norm{D_{0+}^\alpha \eta}_{L^1(0, s_m)} \le C_{\alpha,p,C_0,\rho},
  \qquad
  \norm[\big]{D_{0+}^{\alpha/2}\big((s + R)\theta\big)}_{L^2(0, s_m)} \le C'_{\alpha,p,C_0,\rho}\, s_1^{\frac{1+\alpha}{2}},
\end{equation}
for a suitable fixed ratio $\gamma = R/s_1$ depending only on $\alpha$, $p$, and $C_0$.

\subsection{Estimates for the projection error \texorpdfstring{$\eta$}{eta}}\label{subsec:eta_local}
We first estimate the projection error $\eta=(I-\widetilde Q_{\tau,p})g$ on the first two cells. The kernel in \eqref{eq:rev_g} is singular at $s=\zeta$, and the second cell starts at the endpoint $s_1$ of the first. For $j\ge3$, $\tilde I_j$ is separated from the source. We can therefore differentiate \eqref{eq:rev_g} under the integral sign and use a Taylor polynomial of degree $p$ on $\tilde I_j$. The resulting estimates give the first bound in \eqref{eq:two_targets} and the weighted bounds needed in Subsection~\ref{subsec:energy_duality}.

\begin{lemma}\label{lem:eta_local}
Let $p\ge1$ and $0<\alpha<1$. Suppose that \textup{(M1)} and \textup{(M2)} of Assumption~\ref{ass:mesh_reg} hold. Take $R=\gamma s_1$ with $\gamma\ge2C_0$. Set $\Psi_\eta := (I - \widetilde{Q}_{\tau,p})((s + R)^2 \eta)$ and $\widehat{\Psi}_\eta := (s + R)^{-1}\Psi_\eta$. The following estimates hold uniformly in $m$, $t_*\in[t_{m-1},t_m]$, and $\lambda\ge0$:
\begin{align}
  \norm{D_{0+}^\alpha \eta}_{L^1(0, s_m)} &\le C_{\alpha,p,C_0,\rho}, \label{eq:eta_L1} \\
  \lambda^{1/2}\norm{(s + R)\eta}_{L^2(0, s_m)} + \norm[\big]{D_{0+}^{\alpha/2}\big((s + R)\eta\big)}_{L^2(0, s_m)} &\le C_{\alpha,p,C_0,\rho,\gamma}\, s_1^{\frac{1 + \alpha}{2}}, \label{eq:eta_weighted_H} \\
  \norm{D_{s_m -}^{\alpha/2}\widehat{\Psi}_\eta}_{L^2(0, s_m)} + \norm{(s + R)^{-\alpha/2}\widehat{\Psi}_\eta}_{L^2(0, s_m)} &\le C_{\alpha,p,C_0,\rho,\gamma}\, s_1^{\frac{1 + \alpha}{2}}, \label{eq:Psi_eta_bound}
\end{align}
and for every $v \in H^1(0, s_m)$,
\begin{equation}\label{eq:lam_eta_duality}
  \abs[\big]{\ip{\lambda\eta}{(I - \widetilde{Q}_{\tau,p}) v}_{(0, s_m)}} \le C_{\alpha,p,C_0,\rho,\gamma}\, s_1^{\frac{1 + \alpha}{2}} \norm{(s + R)^{-\alpha/2} v'}_{L^2(0, s_m)}.
\end{equation}
\end{lemma}

\begin{proof}
In the proof of \eqref{eq:eta_L1}, $C$ depends only on $\alpha,p,C_0,\rho$. In the proofs of \eqref{eq:eta_weighted_H}--\eqref{eq:lam_eta_duality}, it may also depend on $\gamma$. From \eqref{eq:rev_g}, \eqref{eq:delta_prop}, $0 \le E_{\alpha,\alpha}(-x) \le \frac{1}{\Gamma(\alpha)}$, and $\int_0^s \lambda k_\lambda(z)\,\mathrm{d}z \le 1$, we obtain the following bounds on $(0,s_m)$:
\begin{equation}\label{eq:g_unif}
  \abs{g(s)} \le \frac{(p+1)^2}{\Gamma(\alpha+1)} s_1^{\alpha - 1}, \qquad
  \lambda\abs{g(s)} \le \frac{(p+1)^2}{s_1}.
\end{equation}
On $\tilde{I}_1$, differentiating \eqref{eq:rev_g} after changing variables $z = s - \zeta$ and using \eqref{eq:delta_prop} gives $\norm{g'}_{L^1(\tilde{I}_1)} \le C_{\alpha,p} s_1^{\alpha-1}$. On $\tilde{I}_2$ (when $m \ge 2$), \eqref{eq:ML_quad} with $r=1$ gives $\abs{k_\lambda'(s-\zeta)} \le C_\alpha (s-\zeta)^{\alpha-2}$, so Tonelli's theorem yields
\[
  \norm{g'}_{L^1(\tilde{I}_2)}
  \le C_\alpha \norm{\tilde{\delta}_{1,s_*}}_{L^\infty(\tilde{I}_1)}
  \int_0^{s_1}\!\int_{s_1}^{s_2} (s-\zeta)^{\alpha-2}\,\mathrm{d}s\,\mathrm{d}\zeta
  \le \frac{C_\alpha (p+1)^2}{\alpha(1-\alpha)} s_1^{\alpha-1}.
\]
Applying Markov's inequality to $\widetilde{Q}_{\tau,p} g$ therefore gives
\begin{equation}\label{eq:eta_near_cell}
  \norm{\eta}_{L^\infty(\tilde{I}_j)} + \norm{\eta'}_{L^1(\tilde{I}_j)} \le C_{\alpha,p,\rho}\, s_1^{\alpha - 1} \qquad \big(1 \le j \le \min\{2, m\}\big).
\end{equation}
If $m=1$, we need only the first-cell estimate. Whenever we use $s_2$ below, we assume $m\ge2$. For $s \ge s_2 \ge (1+\rho^{-1})s_1$ and $\zeta \in [0,s_1]$, we have $s-\zeta \ge (1+2\rho)^{-1}(s+s_1)$. Termwise differentiation and \eqref{eq:ML_quad} give
\[
  \abs{k_\lambda^{(r)}(z)}
  = z^{\alpha-1-r}\abs{E_{\alpha,\alpha-r}(-\lambda z^\alpha)}
  \le \frac{C_{\alpha,r}z^{\alpha-1-r}}{1+\lambda^2z^{2\alpha}}.
\]
For each cell $\tilde{I}_j$ ($3 \le j \le m$), differentiating \eqref{eq:rev_g} $p+1$ times and using $s_j + s_1 \le (1 + C_0)(s + s_1)$ on $\tilde{I}_j$ give
\[
  \norm{g^{(p+1)}}_{L^\infty(\tilde{I}_j)}
  \le C\,\frac{(s_j + s_1)^{\alpha - p - 2}}{1 + \lambda^2(s_j + s_1)^{2\alpha}}.
\]
Let $P_j$ be the Taylor polynomial of $g$ of degree $p$ at $s_{j-1}$. Taylor's theorem gives
\[
 \norm{g-P_j}_{L^\infty(\tilde I_j)}+\tilde\tau_j\norm{(g-P_j)'}_{L^\infty(\tilde I_j)}
 \le C_p\tilde\tau_j^{p+1}\norm{g^{(p+1)}}_{L^\infty(\tilde I_j)} .
\]
On this cell $\eta=(I-\widetilde Q_{\tau,p})(g-P_j)$. By Markov's inequality the derivative of $\widetilde Q_{\tau,p}(g-P_j)$ is bounded in $L^\infty(\tilde I_j)$ by $2p^2\kappa_p\tilde\tau_j^{-1}\norm{g-P_j}_{L^\infty(\tilde I_j)}$. Combining these bounds with the $L^\infty$ stability of the projection yields
\begin{equation}\label{eq:eta_far_cell}
  \norm{\eta}_{L^\infty(\tilde{I}_j)} + \tilde{\tau}_j\norm{\eta'}_{L^\infty(\tilde{I}_j)}
  \le C\,\frac{\tilde{\tau}_j^{p+1}(s_j + s_1)^{\alpha - p - 2}}{1 + \lambda^2 (s_j + s_1)^{2\alpha}} \qquad (3 \le j \le m).
\end{equation}

\medskip
To prove \eqref{eq:eta_L1}, set $s_{m+1} := s_m$ and $\tilde{I}_{m+1} := \emptyset$. For any $1 \le j \le m$, piecewise integration by parts gives
\[
  \norm{D_{0+}^\alpha(\eta\chi_{\tilde{I}_j})}_{L^1(\tilde{I}_j \cup \tilde{I}_{j+1})} \le C\tilde{\tau}_j^{1-\alpha}\big(\norm{\eta}_{L^\infty(\tilde{I}_j)} + \norm{\eta'}_{L^1(\tilde{I}_j)}\big).
\]
For $j=m-1$ or $j=m$ this covers the whole interval to the right of $s_{j-1}$. For $1\le j\le m-2$, we still have to estimate the integral over $(s_{j+1},s_m)$. On this interval, Fubini's theorem and $s_{j+1}-\zeta\ge\tilde\tau_{j+1}\ge\rho^{-1}\tilde\tau_j$ give
\[
  \int_{s_{j+1}}^{s_m}\abs[\big]{D_{0+}^\alpha(\eta\chi_{\tilde{I}_j})(s)}\,\mathrm{d}s
  \le \frac{1}{\Gamma(1-\alpha)}\int_{\tilde{I}_j}\abs{\eta(\zeta)}(s_{j+1}-\zeta)^{-\alpha}\,\mathrm{d}\zeta
  \le \frac{\rho^\alpha}{\Gamma(1-\alpha)}\tilde{\tau}_j^{1-\alpha}\norm{\eta}_{L^\infty(\tilde{I}_j)}.
\]
Summing over $j$ and using \eqref{eq:eta_near_cell}--\eqref{eq:eta_far_cell} together with $\tilde{\tau}_j^{p+1-\alpha} \le (C_0s_1)^{p+1-\alpha}$, we obtain
\[
  \norm{D_{0+}^\alpha\eta}_{L^1(0,s_m)}
  \le C + Cs_1^{p+1-\alpha}\int_{s_2}^\infty(u+s_1)^{\alpha-p-2}\,\mathrm{d}u
  \le C_{\alpha,p,C_0,\rho}.
\]

\medskip
We next prove \eqref{eq:eta_weighted_H} and \eqref{eq:Psi_eta_bound}. Multiplying the two bounds in \eqref{eq:g_unif} controls $\lambda\norm{(s+R)\eta}_{L^2}^2$ on $(0,s_{\min\{2,m\}})$. For $j\ge3$, \eqref{eq:eta_far_cell} and $\lambda(s_j+s_1)^\alpha(1+\lambda^2(s_j+s_1)^{2\alpha})^{-2}\le1/2$ yield
\[
  \sum_{j=3}^m\lambda\norm{(s+R)\eta}_{L^2(\tilde{I}_j)}^2
  \le Cs_1^{2p+2}\int_{s_2}^\infty(u+s_1)^{\alpha-2p-2}\,\mathrm{d}u
  \le Cs_1^{1+\alpha}.
\]
Set $s_*' := s_{\min\{2,m\}}$ and split $v=v\chi_{(0,s_*')}+v\chi_{(s_*',s_m)}$ for $v\in\{(s+R)\eta,\widehat{\Psi}_\eta\}$. On $(0,s_*')$, \eqref{eq:rev_mesh} gives $\rho^{-1}s_1\le\tilde{\tau}_j\le\rho s_1$, $s_*'\le(1+\rho)s_1$, and $\gamma s_1\le s+R\le(1+\rho+\gamma)s_1$. We write
\[
  (s+R)\eta=u-w_1,\qquad \widehat{\Psi}_\eta=u-w_1-w_2,
\]
where
\[
  u:=(s+R)g,\qquad w_1:=(s+R)\widetilde{Q}_{\tau,p}g,\qquad
  w_2:=(s+R)^{-1}\widetilde{Q}_{\tau,p}((s+R)^2\eta).
\]

First consider $u_g:=u\chi_{(0,s_*')}$. From \eqref{eq:rev_g} and \eqref{eq:g_unif}, $g\in C([0,s_*'])$, $g(0)=0$, and $\abs{g(s)}\le C_{\alpha,p}s_1^{\alpha-1}$. Hence $\abs{u(s)}\le Cs_1^\alpha$, and therefore
\[
  \norm{u}_{L^1(0,s_*')}\le Cs_1^{1+\alpha},
  \qquad
  \norm{(s+R)^{-\alpha/2}u_g}_{L^2(0,s_m)}^2\le Cs_1^{1+\alpha}.
\]
Moreover, $(D_{0+}^\alpha+\lambda)g=\tilde{\delta}_{1,s_*}\chi_{\tilde{I}_1}$ together with \eqref{eq:delta_prop} and \eqref{eq:g_unif} gives
\[
  \abs{D_{0+}^\alpha g}\le2(p+1)^2s_1^{-1},
  \qquad
  \abs{D_{0+}^{\alpha-1}g(s)}
  \le\frac1{\Gamma(1-\alpha)}\int_0^s(s-\zeta)^{-\alpha}\abs{g(\zeta)}\,\mathrm{d}\zeta
  \le C
\]
on $(0,s_*')$. The product rule \eqref{eq:comm_fwd} then yields $\norm{D_{0+}^\alpha u}_{L^\infty(0,s_*')}\le C$. Since $g$ is $\alpha$-H\"older continuous on $[0,s_*']$ and $\alpha/2<1/2$, we have $u\in H^{\alpha/2}(0,s_*')={}_0H^{\alpha/2}(0,s_*')$. Pairing $D_{0+}^\alpha u$ with $u$ via Lemma~\ref{lem:frac_op}(i)--(ii) gives
\[
  \cos\!\left(\tfrac{\alpha\pi}{2}\right)\norm{D_{0+}^{\alpha/2}u}_{L^2(0,s_*')}^2
  \le\ip{D_{0+}^\alpha u}{u}_{(0,s_*')}
  \le\norm{D_{0+}^\alpha u}_{L^\infty(0,s_*')}\norm{u}_{L^1(0,s_*')}
  \le Cs_1^{1+\alpha}.
\]
For the zero extension $u_g = u\chi_{(0,s_*')}$ on $(0,s_m)$, the only additional contribution to the fractional seminorm comes from pairs of points on opposite sides of $s_*'$. Since $\alpha<1$ and $|u(x)|\le Cs_1^\alpha$, we have
\[
  \int_0^{s_*'}\abs{u(x)}^2\int_{s_*'}^{s_m}(y-x)^{-1-\alpha}\,\mathrm{d}y\,\mathrm{d}x
  \le\frac1\alpha\int_0^{s_*'}\abs{u(x)}^2(s_*'-x)^{-\alpha}\,\mathrm{d}x
  \le Cs_1^{1+\alpha}.
\]
Thus $u_g\in H^{\alpha/2}(0,s_m)={}_0H^{\alpha/2}(0,s_m)={}^0H^{\alpha/2}(0,s_m)$. Since $u_g$ vanishes on $(s_*',s_m)$, its right-sided fractional derivative vanishes there as well. On $(0,s_*')$ we have $D_{s_m-}^{\alpha/2}u_g=D_{s_*'-}^{\alpha/2}u$. Applying Lemma~\ref{lem:frac_op}(i) first on $(0,s_*')$ and then on $(0,s_m)$, we obtain
\[
  \norm{D_{0+}^{\alpha/2}u_g}_{L^2(0,s_m)}
  \le\sec\!\left(\tfrac{\alpha\pi}{2}\right)\norm{D_{s_*'-}^{\alpha/2}u}_{L^2(0,s_*')}
  \le Cs_1^{\frac{1+\alpha}{2}}.
\]

\medskip
For the projected terms $w_i\chi_{(0,s_*')}$ ($i=1,2$), $L^\infty$-stability of $\widetilde{Q}_{\tau,p}$, \eqref{eq:g_unif}--\eqref{eq:eta_near_cell}, and Markov's inequality give on each cell in $(0,s_*')$
\[
  \norm{\widetilde{Q}_{\tau,p}g}_{L^\infty(\tilde{I}_j)}
  +s_1\norm{(\widetilde{Q}_{\tau,p}g)'}_{L^\infty(\tilde{I}_j)}
  \le Cs_1^{\alpha-1},
\]
and similarly
\[
  \norm{\widetilde{Q}_{\tau,p}((s+R)^2\eta)}_{L^\infty(\tilde{I}_j)}
  +s_1\norm{[\widetilde{Q}_{\tau,p}((s+R)^2\eta)]'}_{L^\infty(\tilde{I}_j)}
  \le Cs_1^{\alpha+1}.
\]
Consequently,
\[
  \norm{w_i}_{L^\infty(\tilde{I}_j)}+s_1\norm{w_i'}_{L^\infty(\tilde{I}_j)}
  \le Cs_1^\alpha,
\]
which implies
\[
  \norm{w_i}_{L^2(\tilde{I}_j)}^2+\tilde{\tau}_j^2\norm{w_i'}_{L^2(\tilde{I}_j)}^2\le Cs_1^{1+2\alpha},
  \qquad
  \norm{(s+R)^{-\alpha/2}(w_i\chi_{(0,s_*')})}_{L^2(0,s_m)}^2\le Cs_1^{1+\alpha}.
\]
Since $w_i\chi_{(0,s_*')}$ vanishes for $s>s_*'$ and $\tilde{\tau}_j^{-\alpha}\le\rho^\alpha s_1^{-\alpha}$, Lemma~\ref{lem:frac_tools}(ii) and Lemma~\ref{lem:frac_op}(i) yield
\[
  \norm{D_{0+}^{\alpha/2}(w_1\chi_{(0,s_*')})}_{L^2(0,s_m)}^2
  +\norm{D_{s_m-}^{\alpha/2}(w_i\chi_{(0,s_*')})}_{L^2(0,s_m)}^2
  \le Cs_1^{-\alpha}\cdot s_1^{1+2\alpha}=Cs_1^{1+\alpha}
  \qquad (i=1,2).
\]
\medskip
On the remaining cells $j\ge3$, \eqref{eq:eta_far_cell} and the cellwise $L^2$ inverse inequality show that both $v=(s+R)\eta$ and $v=\widehat{\Psi}_\eta$ satisfy
\[
  \norm{v}_{L^2(\tilde{I}_j)}+\tilde{\tau}_j\norm{v'}_{L^2(\tilde{I}_j)}
  \le C\tilde{\tau}_j^{p+3/2}(s_j+s_1)^{\alpha-p-1}.
\]
Since $p\ge1$ ensures $2\alpha-2p-2\le2\alpha-4<-1$, Lemma~\ref{lem:frac_tools}(ii) yields
\begin{align*}
  \norm{D_{s_m-}^{\alpha/2}(v\chi_{(s_*',s_m)})}_{L^2(0,s_m)}^2
  &\le C\sum_{j=3}^m \tilde{\tau}_j^{2p+3-\alpha}(s_j+s_1)^{2\alpha-2p-2} \\
  &\le C s_1^{2p+2-\alpha}\int_{s_2}^\infty (u+s_1)^{2\alpha-2p-2}\,\mathrm{d}u
   \le C s_1^{1+\alpha}.
\end{align*}
Lemma~\ref{lem:frac_op}(i) then bounds the corresponding forward derivative of $(s+R)\eta$, and the same argument gives
\[
  \norm{(s+R)^{-\alpha/2}\widehat{\Psi}_\eta\chi_{(s_*',s_m)}}_{L^2(0,s_m)}^2
  \le Cs_1^{1+\alpha}.
\]
Combining the estimates on the two intervals proves \eqref{eq:eta_weighted_H}--\eqref{eq:Psi_eta_bound}.

\medskip
Finally, the Poincar\'e--Wirtinger inequality on $\tilde{I}_k$ gives
\[
  \norm{(I-\widetilde{Q}_{\tau,p})v}_{L^2(\tilde{I}_k)}
  \le\tilde{\tau}_k(s_k+R)^{\alpha/2}
  \norm{(s+R)^{-\alpha/2}v'}_{L^2(\tilde{I}_k)}.
\]
For $1 \le k \le \min\{2, m\}$, $L^2$-contraction of $I - \widetilde{Q}_{\tau,p}$, \eqref{eq:g_unif}, $\tilde{\tau}_k \le \rho s_1$, and $s_k + R \le (1 + \rho + \gamma)s_1$ give
\[
  \norm{\lambda\eta}_{L^2(\tilde{I}_k)} \le C_{p,\rho} s_1^{-1/2},
  \qquad
  \norm{(I - \widetilde{Q}_{\tau,p})v}_{L^2(\tilde{I}_k)} \le C_{\alpha,\rho,\gamma} s_1^{1+\alpha/2}\norm{(s+R)^{-\alpha/2} v'}_{L^2(\tilde{I}_k)},
\]
whose product sums to at most $C s_1^{\frac{1+\alpha}{2}}\norm{(s+R)^{-\alpha/2} v'}_{L^2(0,s_m)}$. For $k \ge 3$, applying the Cauchy--Schwarz inequality together with \eqref{eq:eta_far_cell}, $\lambda(s_k+s_1)^\alpha(1+\lambda^2(s_k+s_1)^{2\alpha})^{-1}\le1/2$, and $s_k + R \le \gamma(s_k + s_1)$ yields
\begin{align*}
  \sum_{k=3}^m \norm{\lambda\eta}_{L^2(\tilde{I}_k)}\norm{(I-\widetilde{Q}_{\tau,p}) v}_{L^2(\tilde{I}_k)}
  &\le C\left(\sum_{k=3}^m \tilde{\tau}_k^{2p+5}(s_k+s_1)^{\alpha-2p-4}\right)^{1/2}\norm{(s+R)^{-\alpha/2} v'}_{L^2(0,s_m)} \\
  &\le C s_1^{\frac{1+\alpha}{2}}\norm{(s+R)^{-\alpha/2} v'}_{L^2(0,s_m)}.
\end{align*}
Adding the bounds for the two groups of cells proves \eqref{eq:lam_eta_duality}.
\end{proof}

\subsection{Weighted energy and duality estimates for \texorpdfstring{$e_G$}{e\_G}}\label{subsec:energy_duality}
The second bound in \eqref{eq:two_targets} concerns $\theta$. Since $\theta=e_G+\eta$ and Lemma~\ref{lem:eta_local} already bounds $\eta$, it remains to estimate $e_G=G-g$. We use the notation
\[
  \widetilde{e}_1 := (s + R) e_G, \qquad
  \mathsf{E} := \norm{D_{0+}^{\alpha/2}\widetilde{e}_1}_{L^2(0,s_m)}, \qquad
  \mathsf{D} := \norm{(s+R)^{\alpha/2} D_{0+}^{\alpha-1} e_G}_{L^2(0,s_m)}.
\]
The natural test function $(s+R)^2e_G$ need not belong to the discrete space. We therefore test \eqref{eq:eG_orth} with $w=\widetilde Q_{\tau,p}((s+R)^2e_G)$. The product rule \eqref{eq:comm_fwd} introduces a term involving $\mathsf D$, and we must also control the error in projecting the test function. For $R=\gamma s_1$ with $\gamma\ge2C_0$, \eqref{eq:rev_mesh} gives $\tilde\tau_k\le C_0s_1\le R/2$. Hence
\[
  \frac{\tilde{\tau}_k}{s_k + R} \le \frac{C_0}{\gamma} \le \frac{1}{2}, \qquad
  \frac{2}{3}(s_k + R) \le s + R \le s_k + R \quad \forall\, s \in \tilde{I}_k \quad (1 \le k \le m).
\]
We need two estimates. Lemma~\ref{lem:energy_comm} bounds $\mathsf E$ in terms of $\mathsf D$ and $s_1^{(1+\alpha)/2}$. Lemma~\ref{lem:ML_duality} bounds $\mathsf D$ in terms of the same power of $s_1$ and a multiple of $\mathsf E$. The coefficient of $\mathsf E$ in the second estimate tends to zero as $\gamma$ increases. We choose $\gamma$ large enough that, after substitution, the coefficient of $\mathsf E$ on the right is at most $1/2$.

\begin{lemma}\label{lem:energy_comm}
Let $p\ge1$ and $0<\alpha<1$. Suppose that \textup{(M1)} and \textup{(M2)} of Assumption~\ref{ass:mesh_reg} hold. There are constants $\gamma_1\ge2$ and $C_{\alpha,p}^{(E)}>0$, depending only on $\alpha$ and $p$, such that for $R=\gamma s_1$ with $\gamma\ge\gamma_1 C_0$,
\begin{equation}\label{eq:energy_comm}
  \norm[\big]{D_{0+}^{\alpha/2}\big((s + R) e_G\big)}_{L^2(0, s_m)} \le C_{\alpha,p,C_0,\rho,\gamma}\, s_1^{\frac{1 + \alpha}{2}} + C_{\alpha,p}^{(E)} \norm{(s + R)^{\alpha/2} D_{0+}^{\alpha - 1} e_G}_{L^2(0, s_m)}.
\end{equation}
\end{lemma}

\begin{proof}
Set $\widetilde{\theta}_1 := (s + R)\theta = \widetilde{e}_1 + (s + R)\eta$, $S := s_1^{(1+\alpha)/2}$, $c_\alpha := \cos(\frac{\alpha\pi}{2})$, and $C_\gamma := C_{\alpha,p,C_0,\rho,\gamma}$. By Lemma~\ref{lem:frac_op}(i), \eqref{eq:comm_pair} (with $v = e_G$ and $w = \widetilde{e}_1$), and \eqref{eq:eG_orth},
\begin{equation}\label{eq:w_energy_start}
  \begin{split}
    c_\alpha \mathsf{E}^2 + \lambda\norm{\widetilde{e}_1}_{L^2(0, s_m)}^2
    &\le \ip[\big]{(D_{0+}^\alpha + \lambda) e_G}{(I - \widetilde{Q}_{\tau,p})\big((s + R)^2 e_G\big)}_{(0, s_m)} \\
    &\quad + \alpha\ip{D_{0+}^{\alpha - 1} e_G}{\widetilde{e}_1}_{(0, s_m)}.
  \end{split}
\end{equation}
For the term containing $\lambda$ in \eqref{eq:w_energy_start}, $L^2$-symmetry of $I - \widetilde{Q}_{\tau,p}$, $(I - \widetilde{Q}_{\tau,p}) e_G = -\eta$, and \eqref{eq:eta_weighted_H} yield
\[
  \abs[\big]{\ip[\big]{\lambda e_G}{(I - \widetilde{Q}_{\tau,p})\big((s+R)^2 e_G\big)}_{(0,s_m)}}
  = \abs[\big]{\ip{\lambda(s+R)\eta}{\widetilde{e}_1}_{(0,s_m)}}
  \le \frac{1}{2}\lambda\norm{\widetilde{e}_1}_{L^2(0,s_m)}^2 + C_\gamma S^2.
\]
To estimate the term involving the fractional derivative in \eqref{eq:w_energy_start}, recall $\Psi_\eta = (I - \widetilde{Q}_{\tau,p})((s+R)^2\eta)$ from Lemma~\ref{lem:eta_local}. Since $e_G=\theta-\eta$, we have $(I-\widetilde Q_{\tau,p})((s+R)^2 e_G)=\Psi_\theta-\Psi_\eta$, where
\[
  \Psi_\theta := (I - \widetilde{Q}_{\tau,p})\big((s+R)^2\theta\big), \qquad
  \widehat{\Psi}_\theta := (s+R)^{-1}\Psi_\theta.
\]
Let $\bar s_k=(s_{k-1}+s_k)/2$. Since $(\bar s_k+R)^2\theta$ has degree at most $p$ on $\tilde I_k$, we have
\[
 \Psi_\theta|_{\tilde I_k}
 =(I-\widetilde Q_{\tau,p})\big[((s+R)^2-(\bar s_k+R)^2)\theta\big]\big|_{\tilde I_k}
 \in\cP_{p+2}(\tilde I_k).
\]
We use $|s-\bar s_k|\le\tilde\tau_k/2$ and $\frac23(s_k+R)\le s+R\le s_k+R$. The polynomial inverse inequality on $\cP_{p+2}(\tilde I_k)$ then gives
\[
  \norm{\widehat{\Psi}_\theta}_{L^2(\tilde{I}_k)} + \tilde{\tau}_k\norm{\widehat{\Psi}_\theta'}_{L^2(\tilde{I}_k)}
  \le C_p\frac{\tilde{\tau}_k}{s_k+R}\norm{\widetilde{\theta}_1}_{L^2(\tilde{I}_k)}, \qquad 1 \le k \le m.
\]
From $\widetilde{\theta}_1 = \widetilde{e}_1 + (s+R)\eta$ and \eqref{eq:eta_weighted_H}, we have $\norm{D_{0+}^{\alpha/2}\widetilde{\theta}_1}_{L^2(0,s_m)} \le \mathsf{E} + C_\gamma S$. Applying Lemma~\ref{lem:frac_tools}(ii) with $\tilde{\tau}_k/(s_k+R) \le C_0/\gamma$ and $(s_k + R)^{-\alpha} \le s^{-\alpha}$ on $\tilde{I}_k$, together with Lemma~\ref{lem:frac_tools}(i), therefore yields
\begin{align*}
  \norm{D_{s_m-}^{\alpha/2}\widehat{\Psi}_\theta}_{L^2(0,s_m)}
  &\le C_{\alpha,p}\left(\frac{C_0}{\gamma}\right)^{1-\alpha/2}\norm{s^{-\alpha/2}\widetilde{\theta}_1}_{L^2(0,s_m)}
   \le C_{\alpha,p}'\left(\frac{C_0}{\gamma}\right)^{1-\alpha/2}\big(\mathsf{E} + C_\gamma S\big), \\
  \norm{(s+R)^{-\alpha/2}\widehat{\Psi}_\theta}_{L^2(0,s_m)}
  &\le C_{\alpha,p}''\frac{C_0}{\gamma}\big(\mathsf{E} + C_\gamma S\big).
\end{align*}
Pairing $\Psi_\theta = (s+R)\widehat{\Psi}_\theta$ with $D_{0+}^\alpha e_G$ in \eqref{eq:comm_pair} gives
\[
  \abs[\big]{\ip{D_{0+}^\alpha e_G}{\Psi_\theta}_{(0,s_m)}}
  \le C_{\alpha,p}'\left(\frac{C_0}{\gamma}\right)^{1-\alpha/2}\mathsf{E}(\mathsf{E} + C_\gamma S)
    + \alpha C_{\alpha,p}''\frac{C_0}{\gamma}\mathsf{D}(\mathsf{E} + C_\gamma S),
\]
while \eqref{eq:comm_pair} with \eqref{eq:Psi_eta_bound} and \eqref{eq:frac_Hardy} yield
\[
  \abs[\big]{\ip{D_{0+}^\alpha e_G}{\Psi_\eta}_{(0,s_m)}} \le C_\gamma S(\mathsf{E} + \mathsf{D}), \qquad
  \alpha\abs[\big]{\ip{D_{0+}^{\alpha-1} e_G}{\widetilde{e}_1}_{(0,s_m)}} \le C_\alpha \mathsf{D}\mathsf{E}.
\]

We substitute these estimates into \eqref{eq:w_energy_start}, cancel $\frac{1}{2}\lambda\norm{\widetilde{e}_1}_{L^2(0,s_m)}^2$, and use $C_0/\gamma \le 1/2$. We apply Young's inequality to the terms linear in $\mathsf E$ and move $\frac{c_\alpha}{2}\mathsf E^2$ to the left. We also bound the terms containing $\mathsf D S$ by $\frac12\mathsf D^2+C_\gamma' S^2$. This gives
\[
  \frac{c_\alpha}{2}\mathsf{E}^2 \le C_{\alpha,p}'\left(\frac{C_0}{\gamma}\right)^{1-\alpha/2}\mathsf{E}^2 + \widetilde{C}_{\alpha,p}\mathsf{D}^2 + \widetilde{C}_{\alpha,p,C_0,\rho,\gamma} S^2.
\]
Setting $\gamma_1 := \max\big\{2,\, (4 C_{\alpha,p}' / c_\alpha)^{\frac{1}{1-\alpha/2}}\big\}$ ensures $C_{\alpha,p}'(C_0/\gamma)^{1-\alpha/2} \le c_\alpha/4$ for all $\gamma \ge \gamma_1 C_0$, proving \eqref{eq:energy_comm} with $C_{\alpha,p}^{(E)} := (4\widetilde{C}_{\alpha,p}/c_\alpha)^{1/2}$.
\end{proof}

To bound $\mathsf D$, we use the backward equation $(D_{s_m-}^\alpha+\lambda)w_\phi=D_{s_m-}^{\alpha-1}f_\phi$. The integral representation below gives $w_\phi\in{}^0 H^1(0,s_m)$. By Galerkin orthogonality \eqref{eq:eG_orth}, we may subtract $\widetilde Q_{\tau,p}w_\phi$ from $w_\phi$ in the error identity. The Poincar\'e--Wirtinger inequality bounds the local $L^2$ projection error by $\tilde\tau_k\norm{w_\phi'}_{L^2(\tilde I_k)}$. Dividing by the weight introduces the small ratio $\tilde\tau_k/(s_k+R)\le C_0/\gamma$. The remaining step is a weighted estimate for $w_\phi'$ uniform in $\lambda$, which follows from \eqref{eq:ML_quad} and Schur's test.

\begin{lemma}\label{lem:ML_duality}
Let $p\ge1$ and $0<\alpha<1$. Suppose that \textup{(M1)} and \textup{(M2)} of Assumption~\ref{ass:mesh_reg} hold. There are constants $\gamma_0\ge2$ and $C_{\alpha,p}^{(D)}>0$, depending only on $\alpha$ and $p$, such that for $R=\gamma s_1$ with $\gamma\ge\gamma_0 C_0$,
\begin{equation}\label{eq:comm_duality}
  \begin{split}
    \norm{(s + R)^{\alpha/2} D_{0+}^{\alpha - 1} e_G}_{L^2(0, s_m)}
    &\le C_{\alpha,p,C_0,\rho,\gamma}\, s_1^{\frac{1 + \alpha}{2}} \\
    &\quad + C_{\alpha,p}^{(D)}\left(\frac{C_0}{\gamma}\right)^{1 - \alpha/2} \norm[\big]{D_{0+}^{\alpha/2}\big((s + R) e_G\big)}_{L^2(0, s_m)}.
  \end{split}
\end{equation}
\end{lemma}

\begin{proof}
By $L^2(0, s_m)$ duality,
\[
  \mathsf{D}
  = \sup_{\substack{\phi \in L^2(0, s_m) \\ \norm{\phi}_{L^2(0, s_m)} = 1}} \ip{D_{0+}^{\alpha-1} e_G}{(s + R)^{\alpha/2}\phi}_{(0, s_m)}.
\]
Fix an arbitrary test function $\phi \in L^2(0, s_m)$ with $\norm{\phi}_{L^2(0, s_m)} = 1$, and set $f_\phi(\xi) := (\xi + R)^{\alpha/2}\phi(\xi)$, which belongs to $L^2(0, s_m)$ since $0 < R \le \xi + R \le s_m + R < \infty$. It suffices to bound $\ip{D_{0+}^{\alpha-1} e_G}{f_\phi}_{(0, s_m)}$ uniformly in $\phi$. We divide the proof into four steps.

\emph{Step 1. The backward equation.}
Define the backward convolution
\begin{equation}\label{eq:w_phi_def}
  w_\phi(s) := \int_s^{s_m} E_{\alpha,1}\big(-\lambda(\xi - s)^\alpha\big)\, f_\phi(\xi)\,\mathrm{d}\xi, \qquad 0 \le s \le s_m.
\end{equation}
The kernel in \eqref{eq:w_phi_def} is continuous and bounded by one, and $f_\phi\in L^1(0,s_m)$. Thus $w_\phi$ is continuous on $[0,s_m]$ and $w_\phi(s_m)=0$. To verify the backward equation, expand $E_{\alpha,1}(-\lambda(z-u)^\alpha)$ in its defining series. Uniform convergence on bounded intervals permits termwise integration against $u^{-\alpha}/\Gamma(1-\alpha)$. The beta integral
\[
 \int_0^z u^{-\alpha}(z-u)^{k\alpha}\,\mathrm du
 =\frac{\Gamma(1-\alpha)\Gamma(k\alpha+1)}{\Gamma((k-1)\alpha+2)}z^{(k-1)\alpha+1}
\]
gives
\[
  M(z) := \frac{1}{\Gamma(1-\alpha)}\int_0^z u^{-\alpha} E_{\alpha,1}\big(-\lambda(z - u)^\alpha\big)\,\mathrm{d}u
  = \frac{z^{1-\alpha}}{\Gamma(2-\alpha)} - \lambda z E_{\alpha,2}(-\lambda z^\alpha), \qquad z \ge 0.
\]
Because $(t - s)^{-\alpha} \in L^1(s, \xi)$ and $0 < E_{\alpha,1} \le 1$, Fubini's theorem applies to $D_{s_m-}^{\alpha-1} w_\phi$. The substitutions $u = t - s$ and $z = \xi - s$ in the inner integral give
\begin{align*}
  (D_{s_m-}^{\alpha-1} w_\phi)(s)
  &= \int_s^{s_m} f_\phi(\xi)\left[\frac{1}{\Gamma(1-\alpha)}\int_s^\xi (t - s)^{-\alpha} E_{\alpha,1}\big(-\lambda(\xi - t)^\alpha\big)\,\mathrm{d}t\right]\mathrm{d}\xi \\
  &= \int_s^{s_m} M(\xi - s)\, f_\phi(\xi)\,\mathrm{d}\xi.
\end{align*}
Since $\alpha<1$, we have $M(0)=0$. Termwise differentiation gives $(zE_{\alpha,2}(-\lambda z^\alpha))'=E_{\alpha,1}(-\lambda z^\alpha)$. Thus $M'(z)=z^{-\alpha}/\Gamma(1-\alpha)-\lambda E_{\alpha,1}(-\lambda z^\alpha)$ belongs to $L^1(0,s_m)$. Differentiating the integral with respect to $s$ gives no boundary term at $\xi=s$, so
\[
  (D_{s_m-}^\alpha w_\phi)(s)
  = -\frac{\mathrm{d}}{\mathrm{d}s}(D_{s_m-}^{\alpha-1} w_\phi)(s)
  = \int_s^{s_m} M'(\xi - s)\, f_\phi(\xi)\,\mathrm{d}\xi
  = (D_{s_m-}^{\alpha-1} f_\phi)(s) - \lambda w_\phi(s),
\]
that is,
\begin{equation}\label{eq:w_phi_pde}
  (D_{s_m-}^\alpha + \lambda) w_\phi = D_{s_m-}^{\alpha-1} f_\phi \qquad \text{a.e.\ on } (0, s_m).
\end{equation}

\emph{Step 2. A weighted estimate for $w_\phi'$.}
The kernel in \eqref{eq:w_phi_def} has value one at zero and derivative $-\lambda k_\lambda(z)$ in $L^1(0,s_m)$. As $f_\phi\in L^2(0,s_m)$, differentiation of the convolution and Young's inequality give $w_\phi'\in L^2(0,s_m)$. Together with the terminal condition this yields $w_\phi\in{}^0H^1(0,s_m)$, with
\[
  w_\phi'(s) = -f_\phi(s) + \lambda\int_s^{s_m} (\xi - s)^{\alpha-1} E_{\alpha,\alpha}\big(-\lambda(\xi - s)^\alpha\big)\, f_\phi(\xi)\,\mathrm{d}\xi.
\]
Substituting $f_\phi(\xi) = (\xi + R)^{\alpha/2}\phi(\xi)$ and multiplying by $-(s + R)^{-\alpha/2}$, we obtain $-(s + R)^{-\alpha/2} w_\phi'(s) = \phi(s) - (\mathcal{K}_\lambda \phi)(s)$, where $\mathcal{K}_\lambda$ is the integral operator on $L^2(0, s_m)$ with nonnegative kernel
\[
  K_\lambda(s, \xi) := \lambda(\xi - s)^{\alpha-1} E_{\alpha,\alpha}\big(-\lambda(\xi - s)^\alpha\big)\left(\frac{\xi + R}{s + R}\right)^{\alpha/2} \chi_{\{\xi > s\}}.
\]
If $\lambda = 0$, then $K_0 \equiv 0$ and $\norm{(s+R)^{-\alpha/2} w_\phi'}_{L^2(0,s_m)} = \norm{\phi}_{L^2(0,s_m)} = 1$. For $\lambda > 0$, we split $K_\lambda = K_\lambda^{\mathrm{near}} + K_\lambda^{\mathrm{far}}$ into the regions $0 < \xi - s \le s + R$ and $\xi - s > s + R$. When $0 < \xi - s \le s + R$, we have $\xi + R \le 2(s + R)$, so
\[
  0 \le K_\lambda^{\mathrm{near}}(s,\xi) \le 2^{\alpha/2} \lambda k_\lambda(\xi - s)\chi_{\{\xi > s\}}, \qquad
  \norm{\mathcal{K}_\lambda^{\mathrm{near}}\phi}_{L^2(0, s_m)} \le 2^{\alpha/2},
\]
where the operator bound follows from Young's convolution inequality and $\norm{\lambda k_\lambda}_{L^1(0,\infty)} = 1$.

When $\xi - s > s + R$, we have $\xi + R < 2(\xi - s)$, so $(\xi - s)^{-1} < 2(\xi + R)^{-1}$. Applying \eqref{eq:ML_quad} ($r = 0$) together with $\lambda z^\alpha / (1 + \lambda^2 z^{2\alpha}) \le 1/2$ ($z = \xi - s$) yields
\[
  K_\lambda^{\mathrm{far}}(s, \xi)
  \le \frac{C_{\alpha,0}\,\lambda(\xi - s)^\alpha}{1 + \lambda^2(\xi - s)^{2\alpha}}\,(\xi - s)^{-1}\left(\frac{\xi + R}{s + R}\right)^{\alpha/2}
  \le C_\alpha'\,(s + R)^{-\alpha/2}(\xi + R)^{\alpha/2 - 1}\,\chi_{\{\xi > s\}},
\]
with $C_\alpha' := C_{\alpha,0}$. Applying Schur's test on $L^2(0, s_m)$ with weight $\omega(u) := (u + R)^{-1/2}$ and using $\alpha/2 \in (0, 1/2)$ (so $(\alpha - 3)/2 < -1$ and $-(1 + \alpha)/2 > -1$), we obtain
\begin{align*}
  \int_s^{s_m} (s + R)^{-\alpha/2}(\xi + R)^{\alpha/2 - 1} \omega(\xi)\,\mathrm{d}\xi
  &\le (s + R)^{-\alpha/2}\int_s^\infty (\xi + R)^{\frac{\alpha - 3}{2}}\,\mathrm{d}\xi
   = \frac{2}{1 - \alpha}\,\omega(s), \\
  \int_0^\xi (s + R)^{-\alpha/2}(\xi + R)^{\alpha/2 - 1} \omega(s)\,\mathrm{d}s
  &= (\xi + R)^{\alpha/2 - 1}\int_0^\xi (s + R)^{-\frac{1 + \alpha}{2}}\,\mathrm{d}s
   \le \frac{2}{1 - \alpha}\,\omega(\xi).
\end{align*}
Hence $\norm{\mathcal{K}_\lambda^{\mathrm{far}}\phi}_{L^2(0, s_m)} \le \frac{2 C_\alpha'}{1 - \alpha}$ independently of $\lambda$, $R$, and $s_m$. Combining both regions via the triangle inequality gives the uniform weighted $H^1$ estimate
\begin{equation}\label{eq:w_phi_H1}
  \norm{(s + R)^{-\alpha/2} w_\phi'}_{L^2(0, s_m)} \le 1 + 2^{\alpha/2} + \frac{2 C_\alpha'}{1 - \alpha} =: C_\alpha.
\end{equation}

\emph{Step 3. The duality identity.}
Set $\Phi_w := (I - \widetilde{Q}_{\tau,p}) w_\phi$ and $\widehat{\Phi}_w := (s + R)^{-1}\Phi_w$. Both functions belong to $H^1(\widetilde{\cT}_\tau)$ because $w_\phi\in H^1(0,s_m)$ and $R>0$. Hence $\widehat{\Phi}_w\in{}^0 H^{\alpha/2}(0,s_m)$ by Lemma~\ref{lem:frac_tools}(ii). Moreover, $e_G = G - g \in {}_0 H^{\alpha/2}(0, s_m) \cap L^\infty(0, s_m)$ and $w_\phi \in {}^0 H^1(0, s_m) \subset {}^0 H^{\alpha/2}(0, s_m)$ satisfy
\[
  D_{0+}^\alpha e_G = D_{0+}^\alpha G - (\tilde{\delta}_{1,s_*}\chi_{\tilde{I}_1} - \lambda g) \in L^{2/(1+\alpha)}(0, s_m), \qquad
  D_{s_m-}^\alpha w_\phi = D_{s_m-}^{\alpha-1} f_\phi - \lambda w_\phi \in L^2(0, s_m).
\]
We apply Fubini's theorem to $D_{0+}^{\alpha-1}$, substitute \eqref{eq:w_phi_pde}, and integrate $D_{s_m-}^\alpha$ by parts via Lemma~\ref{lem:frac_op}(ii). Using the Galerkin orthogonality $\ip{(D_{0+}^\alpha + \lambda)e_G}{\widetilde{Q}_{\tau,p} w_\phi}_{(0, s_m)} = 0$ from \eqref{eq:eG_orth} then gives
\begin{align*}
  \ip{D_{0+}^{\alpha-1} e_G}{f_\phi}_{(0, s_m)}
  &= \ip{e_G}{D_{s_m-}^{\alpha-1} f_\phi}_{(0, s_m)}
   = \ip{e_G}{(D_{s_m-}^\alpha + \lambda) w_\phi}_{(0, s_m)} \\
  &= \ip{(D_{0+}^\alpha + \lambda) e_G}{w_\phi}_{(0, s_m)}
   = \ip{(D_{0+}^\alpha + \lambda) e_G}{\Phi_w}_{(0, s_m)}.
\end{align*}
For the term involving the fractional derivative, write $\Phi_w=(s+R)\widehat{\Phi}_w$ with $\widehat{\Phi}_w\in{}^0H^{\alpha/2}(0,s_m)$. By \eqref{eq:comm_pair},
\[
  \ip{D_{0+}^\alpha e_G}{\Phi_w}_{(0, s_m)}
  = \ip{D_{0+}^{\alpha/2}\widetilde{e}_1}{D_{s_m-}^{\alpha/2}\widehat{\Phi}_w}_{(0, s_m)} - \alpha\ip{D_{0+}^{\alpha-1} e_G}{\widehat{\Phi}_w}_{(0, s_m)}.
\]
For the reaction term, $\Phi_w$ is orthogonal to the discrete space. By \eqref{eq:eG_orth},
\[
 \ip{\lambda e_G}{\Phi_w}_{(0,s_m)}
 =\ip{\lambda(I-\widetilde Q_{\tau,p})e_G}{\Phi_w}_{(0,s_m)}
 =-\ip{\lambda\eta}{\Phi_w}_{(0,s_m)} .
\]
Combining these identities gives
\begin{equation}\label{eq:duality_three_terms}
  \begin{split}
    \ip{D_{0+}^{\alpha-1} e_G}{(s + R)^{\alpha/2}\phi}_{(0, s_m)}
    &= \ip{D_{0+}^{\alpha/2}\widetilde{e}_1}{D_{s_m-}^{\alpha/2}\widehat{\Phi}_w}_{(0, s_m)} \\
    &\quad - \alpha\ip{D_{0+}^{\alpha-1} e_G}{\widehat{\Phi}_w}_{(0, s_m)} - \ip{\lambda\eta}{\Phi_w}_{(0, s_m)}.
  \end{split}
\end{equation}

\emph{Step 4. Estimates for the three terms in \eqref{eq:duality_three_terms}.}
For the third term, \eqref{eq:lam_eta_duality} (with $v = w_\phi$) and \eqref{eq:w_phi_H1} directly give, with $C_\gamma' := C_{\alpha,p,C_0,\rho,\gamma}'$,
\[
  \abs[\big]{\ip{\lambda\eta}{\Phi_w}_{(0, s_m)}}
  \le C_{\alpha,p,C_0,\rho,\gamma}\, s_1^{\frac{1+\alpha}{2}}\norm{(s + R)^{-\alpha/2} w_\phi'}_{L^2(0, s_m)}
  \le C_\gamma'\, s_1^{\frac{1+\alpha}{2}}.
\]
To estimate $\widehat{\Phi}_w$ in the first two terms, let $\bar{w}_k := \widetilde{Q}_{\tau,0} w_\phi$ denote the cell mean of $w_\phi$ on $\tilde{I}_k$, and set $q := \widetilde{Q}_{\tau,p}(w_\phi - \bar{w}_k) \in \cP_p(\tilde{I}_k)$ so that $\Phi_w = (w_\phi - \bar{w}_k) - q$ on $\tilde{I}_k$. By $L^2$-orthogonality and the Poincar\'e--Wirtinger inequality on $\tilde{I}_k$, we have
\[
  \max\big\{\norm{\Phi_w}_{L^2(\tilde{I}_k)},\, \norm{q}_{L^2(\tilde{I}_k)}\big\}
  \le \norm{w_\phi - \bar{w}_k}_{L^2(\tilde{I}_k)}
  \le \tilde{\tau}_k \norm{w_\phi'}_{L^2(\tilde{I}_k)}.
\]
Combining $\Phi_w' = w_\phi' - q'$ with the polynomial inverse inequality $\norm{q'}_{L^2(\tilde{I}_k)} \le C_{\mathrm{inv},p}\tilde{\tau}_k^{-1}\norm{q}_{L^2(\tilde{I}_k)}$ therefore yields
\[
  \norm{\Phi_w}_{L^2(\tilde{I}_k)} + \tilde{\tau}_k\norm{\Phi_w'}_{L^2(\tilde{I}_k)}
  \le (2 + C_{\mathrm{inv},p})\,\tilde{\tau}_k\norm{w_\phi'}_{L^2(\tilde{I}_k)}, \qquad 1 \le k \le m.
\]
Differentiating $\widehat{\Phi}_w = (s + R)^{-1}\Phi_w$ on $\tilde{I}_k$ gives $\widehat{\Phi}_w' = (s + R)^{-1}\Phi_w' - (s + R)^{-2}\Phi_w$. Using $\frac{2}{3}(s_k + R) \le s + R \le s_k + R$ and $\tilde{\tau}_k/(s + R) \le \frac{3}{2}\tilde{\tau}_k/(s_k + R) \le 3/4$, we obtain
\begin{equation}\label{eq:Phi_w_cell}
  \norm{\widehat{\Phi}_w}_{L^2(\tilde{I}_k)} + \tilde{\tau}_k\norm{\widehat{\Phi}_w'}_{L^2(\tilde{I}_k)}
  \le \frac{C_p \tilde{\tau}_k}{s_k + R}\norm{w_\phi'}_{L^2(\tilde{I}_k)}, \qquad 1 \le k \le m,
\end{equation}
where $C_p$ depends only on $p$. We insert \eqref{eq:Phi_w_cell} into \eqref{eq:broken_H1_loc} and use $\tilde\tau_k/(s_k+R)\le C_0/\gamma$ and $(s_k+R)^{-\alpha}\le(s+R)^{-\alpha}$ on $\tilde I_k$. The weighted estimate \eqref{eq:w_phi_H1} then gives
\begin{align*}
  \norm{D_{s_m-}^{\alpha/2}\widehat{\Phi}_w}_{L^2(0, s_m)}^2
  &\le C_\alpha'' C_p^2 \sum_{k=1}^m \left(\frac{\tilde{\tau}_k}{s_k + R}\right)^{2 - \alpha} (s_k + R)^{-\alpha}\norm{w_\phi'}_{L^2(\tilde{I}_k)}^2 \\
  &\le C_\alpha'' C_p^2 \left(\frac{C_0}{\gamma}\right)^{2 - \alpha} \norm{(s + R)^{-\alpha/2} w_\phi'}_{L^2(0, s_m)}^2
   \le (C_{\alpha,p}')^2 \left(\frac{C_0}{\gamma}\right)^{2 - \alpha}.
\end{align*}
Similarly, combining $\frac{2}{3}(s_k + R) \le s + R \le s_k + R$ on $\tilde{I}_k$ with \eqref{eq:Phi_w_cell}, $\tilde{\tau}_k/(s_k + R) \le C_0/\gamma$, and \eqref{eq:w_phi_H1} bounds the weighted $L^2$ norm of $\widehat{\Phi}_w$ by
\[
  \norm{(s + R)^{-\alpha/2}\widehat{\Phi}_w}_{L^2(0, s_m)}^2
  \le \left(\frac{3}{2}\right)^\alpha C_p^2 \sum_{k=1}^m \left(\frac{\tilde{\tau}_k}{s_k + R}\right)^2 \norm{(s + R)^{-\alpha/2} w_\phi'}_{L^2(\tilde{I}_k)}^2
  \le (C_{\alpha,p}'')^2 \left(\frac{C_0}{\gamma}\right)^2,
\]
where both $C_{\alpha,p}'$ and $C_{\alpha,p}''$ depend only on $(\alpha, p)$. We apply the Cauchy--Schwarz inequality to the first two terms of \eqref{eq:duality_three_terms}, inserting $(s + R)^{\alpha/2}(s + R)^{-\alpha/2} = 1$ in the second term. Taking the supremum over all $\phi \in L^2(0, s_m)$ with $\norm{\phi}_{L^2(0, s_m)} = 1$ then gives
\[
  \mathsf{D}
  \le C_\gamma'\, s_1^{\frac{1+\alpha}{2}}
    + C_{\alpha,p}'\left(\frac{C_0}{\gamma}\right)^{1 - \alpha/2}\mathsf{E}
    + \alpha C_{\alpha,p}'' \frac{C_0}{\gamma}\mathsf{D}.
\]
Choosing $\gamma_0 := \max\{2,\, 2\alpha C_{\alpha,p}''\}$ ensures $\alpha C_{\alpha,p}'' C_0/\gamma \le 1/2$ for all $\gamma \ge \gamma_0 C_0$. Moving the last term to the left gives \eqref{eq:comm_duality} with $C_{\alpha,p}^{(D)} := 2 C_{\alpha,p}'$.
\end{proof}

\begin{proof}[Proof of Theorem~\ref{thm:stab_dgp}]
The case $p = 0$ is given by Lemma~\ref{lem:base_p0}. For $p \ge 1$, fix
\[
  \gamma := C_0 \max\Big\{\gamma_0,\, \gamma_1,\, \big(2 C_{\alpha,p}^{(E)} C_{\alpha,p}^{(D)}\big)^{\frac{1}{1-\alpha/2}}\Big\}
\]
and set $R := \gamma s_1$. With this choice of $\gamma$, the constants in Lemmas~\ref{lem:eta_local}--\ref{lem:ML_duality} depend only on $\alpha,p,C_0,\rho$. Substituting \eqref{eq:comm_duality} into \eqref{eq:energy_comm} gives $\mathsf{E} \le C_{\alpha,p,C_0,\rho}\, s_1^{(1+\alpha)/2} + \frac{1}{2}\mathsf{E}$, so $\mathsf{E} \le 2 C_{\alpha,p,C_0,\rho}\, s_1^{(1+\alpha)/2}$. Using $(s + R)\theta = \widetilde{e}_1 + (s + R)\eta$ together with \eqref{eq:eta_weighted_H} yields the second bound in \eqref{eq:two_targets}. Combining \eqref{eq:eta_L1} and \eqref{eq:two_targets} with Proposition~\ref{prop:L1_to_energy} cancels the factor $s_1^{(1+\alpha)/2}$ and proves \eqref{eq:Smp_unif_bound}.
\end{proof}

\section{Pointwise-in-Time Quasi-Optimality and Error Estimates}\label{sec:convergence}
Corollary~\ref{cor:quasi_opt} and Theorem~\ref{thm:stab_dgp} bound the $L^\infty(0,T;X)$ error in terms of the modal projection errors. We first estimate these errors for the homogeneous problem on an arbitrary partition. On the first cell, we integrate the bound for the first derivative in Lemma~\ref{lem:modal_reg}. For $p=0$ the same argument applies on every cell. For $p\ge1$ we use a Taylor polynomial of degree $p$ on each subsequent cell. We then apply these estimates to the grids in Proposition~\ref{prop:three_meshes}.

\begin{lemma}\label{lem:proj_err}
Let $f \equiv 0$, $0 < \alpha < 1$, $p \in \N$, and $u_0 \in D(A^\nu)$ ($0 < \nu \le 1$). On any partition $\cT_\tau$, the solution \eqref{eq:sol_rep} satisfies
\begin{equation}\label{eq:proj_global}
  \left(\sum_{n=0}^\infty \norm{(I - Q_{\tau,p}) u^n}_{L^\infty(0,t_m)}^2\right)^{1/2} \le C_{\alpha,p,\nu} \, \mathcal{A}_{m,p}(\cT_\tau) \norm{u_0}_{D(A^\nu)}, \qquad 1 \le m \le J,
\end{equation}
where
\[
  \mathcal{A}_{m,p}(\cT_\tau) := \begin{cases}
    \displaystyle \max_{1 \le j \le m} \big(t_j^{\nu\alpha} - t_{j-1}^{\nu\alpha}\big), & p = 0, \\[8pt]
    \displaystyle \max\left\{ t_1^{\nu\alpha},\; \max_{2 \le j \le m} \tau_j^{p+1} t_{j-1}^{\nu\alpha - (p+1)} \right\}, & p \ge 1,
  \end{cases}
\]
with the convention $\max_{2 \le j \le m}(\cdots) := 0$ when $m = 1$.
\end{lemma}

\begin{proof}
Write $u^n(t) = e_{\lambda_n}(t) c_n$, where $c_n := \ipp{u_0}{\phi_n}_X$. On $I_1$ (and on every $I_j$ when $p = 0$), \eqref{eq:Lebesgue_Q} and Lemma~\ref{lem:modal_reg} with $m = 1$ give
\begin{align*}
  \norm{(I - Q_{\tau,p})u^n}_{L^\infty(I_j)}
  &\le (1 + \kappa_p)\int_{I_j}\abs{(u^n)'(s)}\,\mathrm{d}s \\
  &\le C_{\alpha,p,\nu}
  \big(t_j^{\nu\alpha} - t_{j-1}^{\nu\alpha}\big)
  \lambda_n^\nu\abs{c_n}.
\end{align*}
For $p \ge 1$ and $2 \le j \le m$, degree-$p$ Taylor approximation at $t_j$ and Lemma~\ref{lem:modal_reg} with $m = p + 1$ yield
\[
  \norm{(I - Q_{\tau,p})u^n}_{L^\infty(I_j)}
  \le C_{\alpha,p}\,\tau_j^{p+1}
  t_{j-1}^{\nu\alpha-(p+1)}\lambda_n^\nu\abs{c_n}.
\]
We square these estimates, sum over $n \in \N$, and use $\sum_{n=0}^\infty\lambda_n^{2\nu}\abs{c_n}^2 = \norm{u_0}_{D(A^\nu)}^2$ to obtain \eqref{eq:proj_global}.
\end{proof}

The next theorem gives the main results. Part~\textup{(i)} compares the scalar error with the best approximation error. Part~\textup{(ii)} gives the error bound in $X$, and part~\textup{(iii)} shows how the rate depends on the time steps.

\begin{theorem}\label{thm:main_dgp}
Let $0<\alpha<1$ and $p\in\N$. Suppose the temporal partition $\cT_\tau$ satisfies Assumption~\textup{\ref{ass:mesh_reg}}. In parts~\textup{(i)} and~\textup{(ii)}, $C_{\alpha,p,\mathrm{mesh}}$ depends only on $\alpha$, $p$, and $(C_0,\rho,c_\star,C_\star)$. In particular, it is independent of $J$, $m$, $T$, and $\lambda$.
\begin{enumerate}
  \item[\textup{(i)}] For all $\lambda \ge 0$, $1 \le m \le J$, and $y \in {}_0 H^{\alpha/2}(0,T) \cap L^\infty(0,t_m)$,
  \begin{equation}\label{eq:main_two_sided}
    \begin{aligned}
      \inf_{w \in \cW_{\tau,p}} \norm{y - w}_{L^\infty(0,t_m)}
      &\le \norm{y - \Pi_{\tau,p}^\lambda y}_{L^\infty(0,t_m)} \\
      &\le C_{\alpha,p,\mathrm{mesh}} \norm{(I - Q_{\tau,p}) y}_{L^\infty(0,t_m)} \\
      &\le (1 + \kappa_p) C_{\alpha,p,\mathrm{mesh}} \inf_{w \in \cW_{\tau,p}} \norm{y - w}_{L^\infty(0,t_m)}.
    \end{aligned}
  \end{equation}
  \item[\textup{(ii)}] Let $u\in {}_0 H^{\alpha/2}(0,T;X)\cap L^2(0,T;D(A^{1/2}))$ be a solution of \eqref{eq:model}, and let $U\in W_{\tau,p}$ solve \eqref{eq:dGp}. Whenever the right-hand side is finite,
  \begin{equation}\label{eq:main_X_reduction}
    \norm{u - U}_{L^\infty(0,t_m; X)} \le C_{\alpha,p,\mathrm{mesh}} \left(\sum_{n=0}^\infty \norm{(I - Q_{\tau,p}) u^n}_{L^\infty(0,t_m)}^2\right)^{1/2}, \qquad 1 \le m \le J.
  \end{equation}
  \item[\textup{(iii)}] When $f \equiv 0$ and $u_0 \in D(A^\nu)$ ($0 < \nu \le 1$),
  \begin{equation}\label{eq:general_mesh_err}
    \norm{u - U}_{L^\infty(0,T; X)} \le C_{\alpha,p,\nu,\mathrm{mesh}} \, \mathcal{A}_{J,p}(\cT_\tau) \norm{u_0}_{D(A^\nu)}.
  \end{equation}
  In particular, on the three mesh families \textup{(i)}--\textup{(iii)} of Proposition~\textup{\ref{prop:three_meshes}},
  \[
    \norm{u - U}_{L^\infty(0,T; X)} \le T^{\nu\alpha}\norm{u_0}_{D(A^\nu)}
    \begin{cases}
      C_{\alpha,p,\nu,\rho_0}\, J^{-\nu\alpha}, & \text{family \textup{(i)}}, \\
      C_{\alpha,p,\nu,\sigma}\, J^{-\min\{\sigma\nu\alpha,\, p+1\}}, & \text{family \textup{(ii)}}, \\
      C_{\alpha,p,\nu,\sigma,c_+/c_-}\, J^{-\min\{\sigma\nu\alpha,\, p+1\}}, & \text{family \textup{(iii)}}.
    \end{cases}
  \]
  Hence choosing $\sigma \ge (p+1)/(\nu\alpha)$ in family~\textup{(ii)} or \textup{(iii)} yields optimal $O(J^{-(p+1)})$ pointwise-in-time accuracy under initial regularity $u_0 \in D(A^\nu)$.
\end{enumerate}
\end{theorem}

\begin{proof}
By Theorem~\ref{thm:stab_dgp}, $1 + S_{m,p}^*(\lambda) \le 1 + C_{\alpha,p,\mathrm{mesh}}^{(S)} =: C_{\alpha,p,\mathrm{mesh}}$ uniformly in $m$ and $\lambda \ge 0$, where $C_{\alpha,p,\mathrm{mesh}}^{(S)}$ denotes the stability constant in \eqref{eq:Smp_unif_bound}. For part~\textup{(i)}, the lower bound is immediate from $\Pi_{\tau,p}^\lambda y \in \cW_{\tau,p}$. As in the proof of Corollary~\ref{cor:quasi_opt}, combining \eqref{eq:duality_id} with $y - \Pi_{\tau,p}^\lambda y = (I - Q_{\tau,p})y - (\Pi_{\tau,p}^\lambda y - Q_{\tau,p}y)$ and then applying Lebesgue's lemma \eqref{eq:Lebesgue_Q} give
\begin{align*}
  \norm{y - \Pi_{\tau,p}^\lambda y}_{L^\infty(0,t_m)}
  &\le C_{\alpha,p,\mathrm{mesh}}\norm{(I - Q_{\tau,p})y}_{L^\infty(0,t_m)} \\
  &\le (1 + \kappa_p)C_{\alpha,p,\mathrm{mesh}}
  \inf_{w \in \cW_{\tau,p}}\norm{y - w}_{L^\infty(0,t_m)},
\end{align*}
which proves the two upper bounds. Part~\textup{(ii)} follows in the same way from \eqref{eq:X_reduction}, since $\Lambda_{m,p} = 1 + \sup_{\lambda > 0}S_{m,p}^*(\lambda) \le C_{\alpha,p,\mathrm{mesh}}$.

For part~\textup{(iii)}, combining \eqref{eq:main_X_reduction} with \eqref{eq:proj_global} from Lemma~\ref{lem:proj_err} at $m = J$ proves \eqref{eq:general_mesh_err}. It remains to estimate $\mathcal{A}_{J,p}(\cT_\tau)$ on the three mesh families. Family~\textup{(i)} is the case $\sigma = 1$ of family~\textup{(iii)}, while family~\textup{(ii)} is the unperturbed case $c_- = c_+ = 1$. We therefore set $\beta := \nu\alpha \in (0,1)$ and assume
\[
  c_-\Delta t_j^{\mathrm{grad}} \le \tau_j \le c_+\Delta t_j^{\mathrm{grad}}, \qquad
  c_- T(j/J)^\sigma \le t_j \le c_+ T(j/J)^\sigma \quad (1 \le j \le J),
\]
where the node bounds follow by summation (with $c_- \le 1 \le c_+$ at $j = J$). Below, $C$ may depend on $\alpha$, $p$, $\nu$, $\sigma$, and $c_+/c_-$, but not on $J$ or $T$. Combining these bounds with $\Delta t_j^{\mathrm{grad}} \le \sigma TJ^{-\sigma}j^{\sigma-1}$ yields
\begin{align}
  c_-TJ^{-\sigma} \le t_1 \le c_+TJ^{-\sigma},
  \qquad t_1^\beta &\le CT^\beta J^{-\sigma\beta}, \label{eq:t1_main_proof} \\
  \tau_j &\le c_2T^{1/\sigma}J^{-1}t_{j-1}^{1-1/\sigma},
  \qquad 2 \le j \le J, \label{eq:tau_time_main_proof}
\end{align}
where $c_2$ depends only on $\sigma$ and $c_+/c_-$.

First let $p = 0$. For $j \ge 2$, concavity of $t \mapsto t^\beta$ and the lower bound for $t_{j-1}$ imply
\begin{align*}
  t_j^\beta - t_{j-1}^\beta
  &\le \beta\tau_jt_{j-1}^{\beta-1} \\
  &\le C TJ^{-\sigma}j^{\sigma-1}
  \left(T\Big(\frac{j-1}{J}\Big)^\sigma\right)^{\beta-1}
  \le CT^\beta J^{-1}\Big(\frac jJ\Big)^{\sigma\beta-1}.
\end{align*}
If $\sigma\beta \ge 1$, the last expression is largest at $j = J$ and is of order $T^\beta J^{-1}$. If $\sigma\beta < 1$, its maximum over $2 \le j \le J$ is of order $T^\beta J^{-\sigma\beta}$. Together with \eqref{eq:t1_main_proof}, this proves $\mathcal{A}_{J,0}(\cT_\tau) \le CT^\beta J^{-\min\{\sigma\beta,1\}}$.

Now let $p \ge 1$ and set $q := p + 1$. By \eqref{eq:tau_time_main_proof},
\[
  \tau_j^q t_{j-1}^{\beta-q}
  \le CT^{q/\sigma}J^{-q}t_{j-1}^{\beta-q/\sigma},
  \qquad 2 \le j \le J.
\]
If $\sigma\beta \ge q$, then $\beta-q/\sigma \ge 0$, and $t_{j-1} \le T$ gives
\[
  T^{q/\sigma}J^{-q}t_{j-1}^{\beta-q/\sigma}
  \le T^\beta J^{-q}.
\]
If $\sigma\beta < q$, then $\beta-q/\sigma < 0$. Using $t_{j-1} \ge t_1 \ge c_-TJ^{-\sigma}$ instead gives
\[
  T^{q/\sigma}J^{-q}t_{j-1}^{\beta-q/\sigma}
  \le CT^\beta J^{-\sigma\beta}.
\]
Combining these two cases with \eqref{eq:t1_main_proof} yields $\mathcal{A}_{J,p}(\cT_\tau) \le CT^\beta J^{-\min\{\sigma\beta,p+1\}}$ for $p \ge 1$. Substituting these bounds into \eqref{eq:general_mesh_err} gives the stated rates. Finally, $\sigma \ge (p+1)/(\nu\alpha)$ implies $\min\{\sigma\nu\alpha,p+1\} = p+1$, which proves the last assertion.
\end{proof}

\begin{remark}\label{rem:extensions}
\textup{(i)} The estimate \eqref{eq:main_X_reduction} applies to any source $f\in L^1(0,T;X)$ for which $u\in {}_0 H^{\alpha/2}(0,T;X)\cap L^2(0,T;D(A^{1/2}))$ and the right-hand side is finite. The stated solution regularity holds, for example, if $f\in L^{2/(1+\alpha)}(0,T;X)$, in particular if $f\in L^2(0,T;X)$.

\textup{(ii)} For a scalar function, \eqref{eq:main_two_sided} bounds the Ritz projection error from above and below in terms of the best approximation error. For $X$-valued functions, \eqref{eq:main_X_reduction} gives only an upper bound. To see why, consider the inequality
\[
 \norm{v}_{L^\infty(0,t_m;X)}
 \le \left(\sum_{n=0}^\infty \norm{v^n}_{L^\infty(0,t_m)}^2\right)^{1/2}.
\]
Take $N$ modes with disjoint time supports and $L^\infty$ norm one, and set all other modes to zero. The left-hand side is one, whereas the right-hand side is $\sqrt N$. Thus a reverse inequality would require a constant that grows with $N$.

\textup{(iii)} The constant in \eqref{eq:main_X_reduction} is independent of the eigenvalues of $A$. We may therefore apply Theorem~\ref{thm:main_dgp} to the problem $(D_{0+}^\alpha(u_h-u_{0,h}))(t)+A_hu_h(t)=f_h(t)$ obtained by a conforming finite element or spectral discretization in space. The constants are independent of the spatial mesh size $h$.
\end{remark}

\section{Numerical Experiments}\label{sec:num}
Throughout this section, we set $T=1$ and consider $\mathrm{dG}(p)$ for $p=0,1,2,3$. Power-graded grids have nodes $t_j=(j/J)^\sigma$. To form a perturbed grid, we multiply each step by an independent uniform random factor in $[0.6,1.4]$ and rescale the steps to sum to one, which places $\tau_j/\Delta t_j^{\mathrm{grad}}$ in $[3/7,7/3]$ ($c_-=3/7$ and $c_+=7/3$ in Proposition~\ref{prop:three_meshes}\textup{(iii)}). In an orthonormal shifted Legendre basis on each cell, we evaluate the diagonal stiffness blocks analytically, and compute the off-diagonal blocks via integration by parts for nearby cells and Gauss--Legendre quadrature for distant cells.

\subsection{Stability on different time grids}\label{subsec:exp1}
We take $\alpha=0.5$ and $\sigma=6$ throughout this subsection, and evaluate the exact functional norm $S_{J,p}(\lambda;t_*)$ in \eqref{eq:Smp_def}--\eqref{eq:exact_opnorm} by solving the discrete Green's function problem in reversed time. First, for $\lambda=1$, $t_*=T^-$, and $J\in\{16,32,64,128\}$, we compare a quasi-uniform grid with alternating short and long steps ($\tau_{2k-1}=2/(3J)$ and $\tau_{2k}=4/(3J)$ for $1\le k\le J/2$, so $\tau_{2k}/\tau_{2k-1}=2$), the power-graded grid, and a randomly perturbed graded grid.

\begin{table}[!htp]
  \centering
  \caption{Values of $S_{J,p}(1;T^-)$ as the number of time steps $J$ increases ($\alpha=0.5$).}
  \label{tab:exp1_mesh}
  \small
  \begin{tabular*}{\linewidth}{@{\extracolsep{\fill}}l r r r r r@{}}
    \toprule
    Temporal grid & $J$ & $p = 0$ & $p = 1$ & $p = 2$ & $p = 3$ \\
    \midrule
    Quasi-uniform ($\tau_{2k} = 2\tau_{2k-1}$) &  16 & 0.7222 & 0.9125 & 1.3046 & 1.6556 \\
                                                  &  32 & 0.7803 & 0.9397 & 1.3304 & 1.6798 \\
                                                  &  64 & 0.8247 & 0.9597 & 1.3489 & 1.6971 \\
                                                  & 128 & 0.8581 & 0.9741 & 1.3622 & 1.7095 \\
    \midrule
    Power-graded ($\sigma = 6$)        &  16 & 0.5403 & 0.8333 & 1.2295 & 1.5822 \\
                                                  &  32 & 0.6399 & 0.8770 & 1.2750 & 1.6249 \\
                                                  &  64 & 0.7251 & 0.9126 & 1.3106 & 1.6580 \\
                                                  & 128 & 0.7945 & 0.9402 & 1.3371 & 1.6826 \\
    \midrule
    Randomly perturbed ($\sigma = 6$)  &  16 & 0.4552 & 0.7964 & 1.1922 & 1.5493 \\
                                                  &  32 & 0.5963 & 0.8615 & 1.2586 & 1.6103 \\
                                                  &  64 & 0.6662 & 0.8994 & 1.2961 & 1.6468 \\
                                                  & 128 & 0.8366 & 0.9535 & 1.3443 & 1.6895 \\
    \bottomrule
  \end{tabular*}
\end{table}

In agreement with Proposition~\ref{prop:three_meshes} and Theorem~\ref{thm:stab_dgp}, Table~\ref{tab:exp1_mesh} shows that $S_{J,p}(1;T^-)$ increases mildly with $J$ while staying uniformly bounded ($\le1.71$) across all three grid families, and random local step perturbations leave the stability values nearly unchanged.

Next, on the power-graded grid with $J=32$, we vary $\lambda\in\{0,1,10,10^2,10^3\}$ at $t_*=T^-$ and test $t_*\in\{t_J^-,(t_{J-1}+t_J)/2,t_{J-1}^+\}$ at $\lambda=1$.

\begin{table}[!htp]
  \centering
  \caption{Values of $S_{32,p}(\lambda;t_*)$ for different choices of $\lambda$ and $t_*$ on the graded grid ($\sigma=6$, $\alpha=0.5$).}
  \label{tab:exp1_param}
  \small
  \begin{tabular*}{\linewidth}{@{\extracolsep{\fill}}l r r r r@{}}
    \toprule
    Parameter ($\sigma = 6,\ J = 32$) & $p = 0$ & $p = 1$ & $p = 2$ & $p = 3$ \\
    \midrule
    $\lambda = 0$, $t_* = T^-$               & 0.7856 & 1.0079 & 1.4012 & 1.7437 \\
    $\lambda = 1$, $t_* = T^-$               & 0.6399 & 0.8770 & 1.2750 & 1.6249 \\
    $\lambda = 10$, $t_* = T^-$              & 0.2021 & 0.4022 & 0.6700 & 0.9517 \\
    $\lambda = 10^2$, $t_* = T^-$            & 0.0253 & 0.0623 & 0.1147 & 0.1781 \\
    $\lambda = 10^3$, $t_* = T^-$            & 0.0026 & 0.0066 & 0.0123 & 0.0195 \\
    \midrule
    $t_* = t_J^-$ ($\lambda = 1$)            & 0.6399 & 0.8770 & 1.2750 & 1.6249 \\
    $t_* = (t_{J-1}+t_J)/2$ ($\lambda = 1$)  & 0.6399 & 0.2338 & 0.4206 & 0.1508 \\
    $t_* = t_{J-1}^+$ ($\lambda = 1$)        & 0.6399 & 0.8436 & 1.0572 & 1.2265 \\
    \bottomrule
  \end{tabular*}
\end{table}

\begin{figure}[!htp]
  \centering
  \IfFileExists{fig_stability.pdf}{%
    \includegraphics[width=0.61\linewidth]{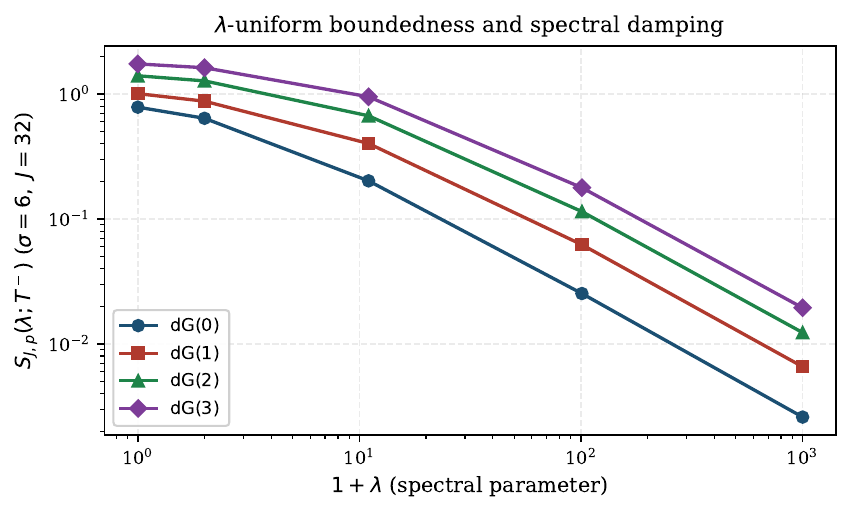}%
  }{%
    \fbox{\parbox{0.61\linewidth}{\centering\vspace{18pt}\small\texttt{fig\_stability.pdf}\vspace{18pt}}}%
  }
  \caption{Effect of $\lambda$ on $S_{32,p}(\lambda;T^-)$ for the grid in Table~\ref{tab:exp1_param}. We use $1+\lambda$ on the horizontal axis to include $\lambda=0$ on a logarithmic scale.}
  \label{fig:stability}
\end{figure}

Table~\ref{tab:exp1_param} confirms the uniform stability bound of Theorem~\ref{thm:stab_dgp} across all tested $\lambda$ and $t_*$. On a fixed grid, the matrix in \eqref{eq:Green_def} takes the form $K+\lambda I$ in our orthonormal basis, so $(K+\lambda I)^{-1}=O(\lambda^{-1})$ yields $S_{32,p}(\lambda;T^-)=O(\lambda^{-1})$ as $\lambda\to\infty$, matching the tenfold decay between $\lambda=10^2$ and $10^3$ in Figure~\ref{fig:stability}. Across the last cell, $S_{32,0}(1;t_*)$ is constant because $\delta_{J,t_*}\equiv\tau_J^{-1}$, whereas for $p\ge1$ the midpoint value is much smaller than either endpoint value since odd-degree Legendre polynomials vanish at the cell midpoint while $\abs{L_{J,\ell}}=1$ at both endpoints.

Finally, for $\lambda=0$, $t_*=T^-$, and $p=0,1,2$, we compare the power-graded grid with geometrically shrinking grids $\tau_j\propto q^j$ ($q\in\{0.7,0.5,0.3,0.2\}$), which violate condition~\textup{(M1)} since $\tau_1/\tau_J=q^{1-J}\to\infty$ as $J\to\infty$.

\begin{figure}[!htp]
  \centering
  \IfFileExists{fig_growth.pdf}{%
    \includegraphics[width=\linewidth]{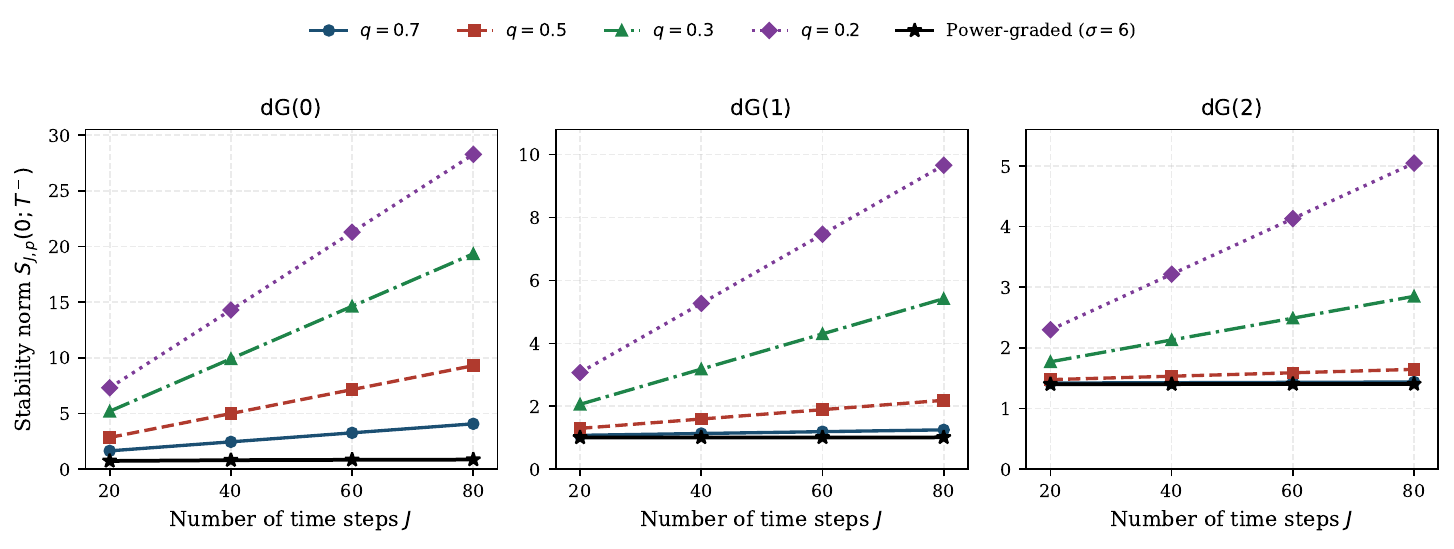}%
  }{%
    \fbox{\parbox{0.92\linewidth}{\centering\vspace{18pt}\small\texttt{fig\_growth.pdf}\vspace{18pt}}}%
  }
  \caption{Values of $S_{J,p}(0;T^-)$ on the graded grid ($\sigma=6$, black stars) and on grids with $\tau_j\propto q^j$ ($\alpha=0.5$). The three panels use different vertical scales.}
  \label{fig:growth}
\end{figure}

In Figure~\ref{fig:growth}, $S_{J,p}(0;T^-)$ stays nearly constant on the graded grid for $20\le J\le80$, whereas on the shrinking grids it grows with $J$, faster for smaller $q$. Whether $S_{J,p}(0;T^-)$ remains bounded as $J\to\infty$ on such grids is still open.

\subsection{Effect of mesh grading on the time discretization error}
In \eqref{eq:model}, we take $X=L^2(0,1)$, $A=-\partial_{xx}$ with homogeneous Dirichlet boundary conditions, $f\equiv0$, and $u_0(x)=x^{0.51}(1-x)$. With eigenpairs $\phi_n(x)=\sqrt{2}\sin(n\pi x)$ and $\lambda_n=n^2\pi^2$ ($n\ge1$), write $c_n=\ipp{u_0}{\phi_n}_X$ and $u^n(t)=c_nE_{\alpha,1}(-\lambda_nt^\alpha)$. Retaining the first $M$ modes in
\[
  u_M(t)=\sum_{n=1}^M u^n(t)\phi_n,
  \qquad
  U_M(t)=\sum_{n=1}^M(\Pi_{\tau,p}^{\lambda_n}u^n)(t)\phi_n,
\]
isolates the pure semidiscrete time error on $\operatorname{span}\{\phi_1,\dots,\phi_M\}$. To test \eqref{eq:main_X_reduction} and Theorem~\ref{thm:main_dgp}\textup{(iii)}, we compute
\[
  \mathcal E_{p,M}=\norm{u_M-U_M}_{L^\infty(0,T;X)},\qquad
  \mathcal R_{p,M}=\frac{\mathcal E_{p,M}}{\left(\sum_{n=1}^M\norm{(I-Q_{\tau,p})u^n}_{L^\infty(0,T)}^2\right)^{1/2}}.
\]
Here $\mathcal E_{p,M}$ is evaluated over a dense set of sample times on each cell (including one-sided nodal limits and points clustered near $t=0$), the modal maxima in $\mathcal R_{p,M}$ are taken separately for each $n$, and convergence orders are computed from unrounded errors via $\log_2\big(\mathcal E_{p,M}(J/2)/\mathcal E_{p,M}(J)\big)$. Since $c_n\sim Cn^{-1.51}$ \cite{LiWangXie2020}, we have $\norm{u_0-u_M(0)}_X=O(M^{-1.01})$ and $u_0\in D(A^\nu)$ for all $0<\nu<\nu_{\max}:=0.505$. We test $(p,\alpha)=(0,0.7),(1,0.5),(2,0.6),(3,0.8)$ with $M=2\times10^4$ unless stated otherwise, and first compare uniform grids, power-graded grids with $\sigma=2(p+1)/\alpha$ (so $\sigma\nu_{\max}\alpha>p+1$), and one randomly perturbed graded grid per $(J,\sigma)$. Letting $\nu\uparrow0.505$ in Proposition~\ref{prop:three_meshes} and Theorem~\ref{thm:main_dgp}\textup{(iii)} predicts asymptotic order $0.505\alpha$ on uniform grids ($0.35,0.25,0.30,0.40$) and optimal order $p+1$ on both the graded and perturbed grids, while \eqref{eq:main_X_reduction} bounds $\mathcal R_{p,M}$ independently of $J$ and $M$.

\begin{table}[!htp]
  \centering
  \caption{Semidiscrete time errors $\mathcal E_{p,M}$, observed orders, and ratios $\mathcal R_{p,M}$ for $M=2\times10^4$. The graded grids use $\sigma=2(p+1)/\alpha$, and the last three columns give the results on the perturbed grids.}
  \label{tab:exp2}
  \small
  \setlength{\tabcolsep}{2.8pt}
  \begin{tabular*}{\linewidth}{@{\extracolsep{\fill}}l r r r r r r r r r r@{}}
    \toprule
    & & \multicolumn{3}{c}{Uniform grids} & \multicolumn{3}{c}{Graded grids} & \multicolumn{3}{c}{Perturbed grids} \\
    \cmidrule(lr){3-5}\cmidrule(lr){6-8}\cmidrule(l){9-11}
    Scheme & $J$ & $\mathcal{E}_{p,M}$ & Order & $\mathcal{R}_{p,M}$ & $\mathcal{E}_{p,M}$ & Order & $\mathcal{R}_{p,M}$ & $\mathcal{E}_{p,M}$ & Order & $\mathcal{R}_{p,M}$ \\
    \midrule
    $\mathrm{dG}(0)$ &  16 & $1.69\mathrm{e}{-1}$ &   -- & 1.080 & $3.16\mathrm{e}{-2}$ &   -- & 0.988 & $3.36\mathrm{e}{-2}$ &   -- & 0.982 \\
    ($\alpha = 0.7$, &  32 & $1.37\mathrm{e}{-1}$ & 0.30 & 1.115 & $1.51\mathrm{e}{-2}$ & 1.07 & 0.906 & $2.08\mathrm{e}{-2}$ & 0.69 & 1.041 \\
    $\sigma = 2/0.7$) & 64 & $1.07\mathrm{e}{-1}$ & 0.36 & 1.144 & $7.18\mathrm{e}{-3}$ & 1.07 & 0.833 & $9.73\mathrm{e}{-3}$ & 1.10 & 0.970 \\
                     & 128 & $8.14\mathrm{e}{-2}$ & 0.39 & 1.161 & $3.44\mathrm{e}{-3}$ & 1.06 & 0.771 & $5.32\mathrm{e}{-3}$ & 0.87 & 0.975 \\
                     & 256 & $6.12\mathrm{e}{-2}$ & 0.41 & 1.167 & $1.66\mathrm{e}{-3}$ & 1.05 & 0.719 & $2.29\mathrm{e}{-3}$ & 1.22 & 0.818 \\
    \midrule
    $\mathrm{dG}(1)$ &   8 & $1.77\mathrm{e}{-1}$ &   -- & 1.013 & $1.60\mathrm{e}{-2}$ &   -- & 0.918 & $1.46\mathrm{e}{-2}$ &   -- & 0.821 \\
    ($\alpha = 0.5$, &  16 & $1.53\mathrm{e}{-1}$ & 0.21 & 1.020 & $4.14\mathrm{e}{-3}$ & 1.95 & 0.853 & $4.08\mathrm{e}{-3}$ & 1.84 & 0.787 \\
    $\sigma = 8$)    &  32 & $1.30\mathrm{e}{-1}$ & 0.24 & 1.027 & $1.04\mathrm{e}{-3}$ & 1.99 & 0.809 & $1.55\mathrm{e}{-3}$ & 1.39 & 0.865 \\
                     &  64 & $1.07\mathrm{e}{-1}$ & 0.27 & 1.033 & $2.62\mathrm{e}{-4}$ & 1.99 & 0.775 & $4.20\mathrm{e}{-4}$ & 1.88 & 0.856 \\
                     & 128 & $8.76\mathrm{e}{-2}$ & 0.29 & 1.038 & $6.59\mathrm{e}{-5}$ & 1.99 & 0.748 & $1.09\mathrm{e}{-4}$ & 1.95 & 0.812 \\
    \midrule
    $\mathrm{dG}(2)$ &   8 & $1.15\mathrm{e}{-1}$ &   -- & 1.028 & $6.55\mathrm{e}{-3}$ &   -- & 0.883 & $7.62\mathrm{e}{-3}$ &   -- & 0.927 \\
    ($\alpha = 0.6$, &  16 & $8.97\mathrm{e}{-2}$ & 0.36 & 1.034 & $8.35\mathrm{e}{-4}$ & 2.97 & 0.794 & $1.83\mathrm{e}{-3}$ & 2.06 & 0.966 \\
    $\sigma = 10$)   &  32 & $6.91\mathrm{e}{-2}$ & 0.38 & 1.037 & $1.04\mathrm{e}{-4}$ & 3.01 & 0.716 & $2.51\mathrm{e}{-4}$ & 2.87 & 0.891 \\
                     &  64 & $5.34\mathrm{e}{-2}$ & 0.37 & 1.037 & $1.28\mathrm{e}{-5}$ & 3.01 & 0.668 & $3.23\mathrm{e}{-5}$ & 2.96 & 0.874 \\
                     & 128 & $4.16\mathrm{e}{-2}$ & 0.36 & 1.036 & $1.61\mathrm{e}{-6}$ & 3.00 & 0.653 & $4.39\mathrm{e}{-6}$ & 2.88 & 0.880 \\
    \midrule
    $\mathrm{dG}(3)$ &   8 & $4.49\mathrm{e}{-2}$ &   -- & 1.037 & $2.40\mathrm{e}{-3}$ &   -- & 0.951 & $5.85\mathrm{e}{-3}$ &   -- & 1.106 \\
    ($\alpha = 0.8$, &  16 & $3.25\mathrm{e}{-2}$ & 0.47 & 1.033 & $1.69\mathrm{e}{-4}$ & 3.83 & 0.878 & $2.75\mathrm{e}{-4}$ & 4.41 & 0.881 \\
    $\sigma = 10$)   &  32 & $2.38\mathrm{e}{-2}$ & 0.45 & 1.031 & $1.15\mathrm{e}{-5}$ & 3.88 & 0.844 & $4.03\mathrm{e}{-5}$ & 2.77 & 1.094 \\
                     &  64 & $1.76\mathrm{e}{-2}$ & 0.44 & 1.030 & $7.35\mathrm{e}{-7}$ & 3.96 & 0.823 & $1.78\mathrm{e}{-6}$ & 4.50 & 0.834 \\
                     & 128 & $1.30\mathrm{e}{-2}$ & 0.43 & 1.029 & $4.69\mathrm{e}{-8}$ & 3.97 & 0.839 & $2.06\mathrm{e}{-7}$ & 3.11 & 1.181 \\
    \bottomrule
  \end{tabular*}
\end{table}

\begin{figure}[!htp]
  \centering
  \IfFileExists{fig_convergence.pdf}{%
    \includegraphics[width=\linewidth]{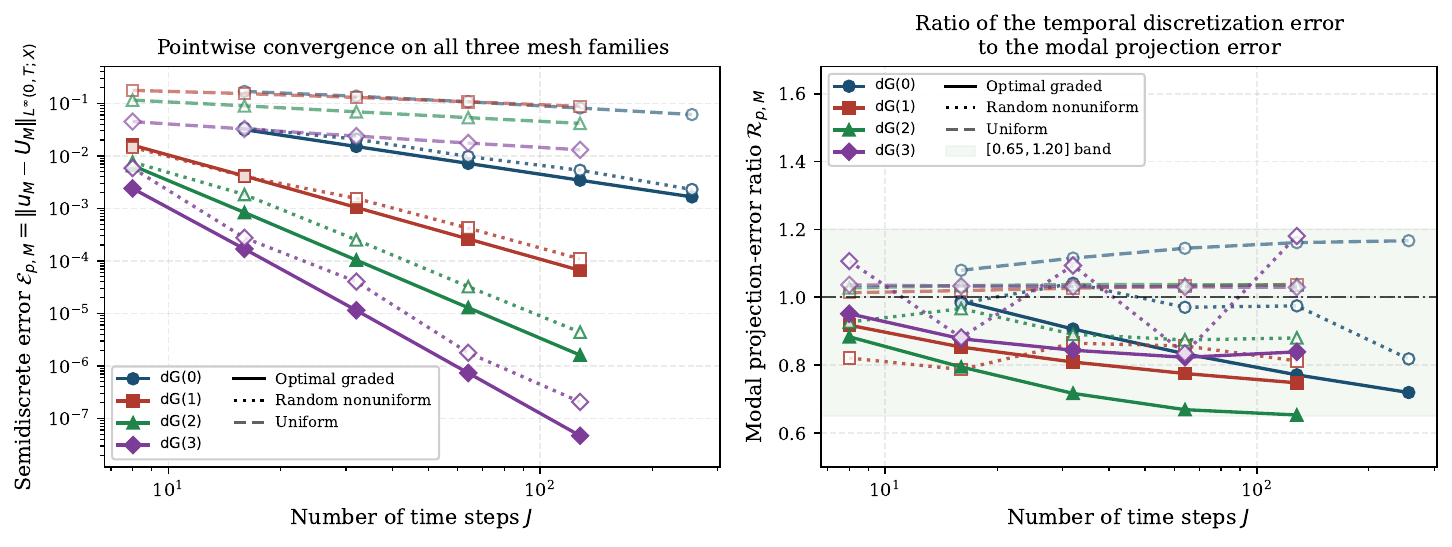}%
  }{%
    \fbox{\parbox{0.92\linewidth}{\centering\vspace{18pt}\small\texttt{fig\_convergence.pdf}\vspace{18pt}}}%
  }
  \caption{Semidiscrete time error $\mathcal E_{p,M}$ \textup{(a)} and quasi-optimality ratio $\mathcal R_{p,M}$ \textup{(b)} from Table~\ref{tab:exp2}. Solid lines correspond to power-graded grids, dotted lines to randomly perturbed grids, and dashed lines to uniform grids; the shaded band $[0.65,1.20]$ is shown for reference.}
  \label{fig:convergence}
\end{figure}

Table~\ref{tab:exp2} and Figure~\ref{fig:convergence}\textup{(a)} confirm these rates: uniform grids suffer from order reduction near $t=0$ (finest-grid orders $0.29$--$0.43$, slightly above $0.505\alpha$ due to pre-asymptotic and finite-$M$ truncation effects), whereas power-graded grids achieve the full optimal orders $1.05,1.99,3.00,3.97$. The randomly perturbed grids retain optimal $O(J^{-(p+1)})$ convergence, with mild order fluctuations caused by independent random realizations across $J$. Across all three grid families and degrees $p=0,1,2,3$, the quasi-optimality ratio $\mathcal R_{p,M}$ stays within $[0.653,1.181]$ without logarithmic growth (Figure~\ref{fig:convergence}\textup{(b)}).

Finally, we halve the grading exponent to $\sigma=(p+1)/\alpha$ on the unperturbed grids for $p=1,2,3$, taking $M=4\times10^4$ when $p=3$ so that $\lambda_M t_1^\alpha\gg1$ up to $J=128$ and the initial singularity is not smoothed out on the first cell. Letting $\nu\uparrow0.505$ in Theorem~\ref{thm:main_dgp}\textup{(iii)} predicts limiting orders $\sigma\nu_{\max}\alpha=0.505(p+1)$, namely $1.01$, $1.515$, and $2.02$.

\begin{table}[!htp]
  \centering
  \caption{Semidiscrete time errors, observed orders, and ratios on power-graded grids with $\sigma=(p+1)/\alpha$ ($M=2\times10^4$ for $p=1,2$; $M=4\times10^4$ for $p=3$).}
  \label{tab:exp3}
  \small
  \setlength{\tabcolsep}{3.5pt}
  \begin{tabular*}{\linewidth}{@{\extracolsep{\fill}}r r r r r r r r r r@{}}
    \toprule
    & \multicolumn{3}{c}{$\mathrm{dG}(1)$, $\alpha = 0.5$, $\sigma = 4$} & \multicolumn{3}{c}{$\mathrm{dG}(2)$, $\alpha = 0.6$, $\sigma = 5$} & \multicolumn{3}{c}{$\mathrm{dG}(3)$, $\alpha = 0.8$, $\sigma = 5$} \\
    \cmidrule(lr){2-4}\cmidrule(lr){5-7}\cmidrule(l){8-10}
    $J$ & $\mathcal{E}_{1,M}$ & Order & $\mathcal{R}_{1,M}$ & $\mathcal{E}_{2,M}$ & Order & $\mathcal{R}_{2,M}$ & $\mathcal{E}_{3,M}$ & Order & $\mathcal{R}_{3,M}$ \\
    \midrule
      8 & $3.10\mathrm{e}{-2}$ &   -- & 0.970 & $6.63\mathrm{e}{-3}$ &   -- & 0.800 & $1.53\mathrm{e}{-3}$ &   -- & 0.779 \\
     16 & $1.42\mathrm{e}{-2}$ & 1.12 & 0.983 & $2.26\mathrm{e}{-3}$ & 1.55 & 0.829 & $3.66\mathrm{e}{-4}$ & 2.07 & 0.774 \\
     32 & $6.77\mathrm{e}{-3}$ & 1.07 & 0.990 & $7.83\mathrm{e}{-4}$ & 1.53 & 0.840 & $8.94\mathrm{e}{-5}$ & 2.03 & 0.773 \\
     64 & $3.29\mathrm{e}{-3}$ & 1.04 & 0.994 & $2.73\mathrm{e}{-4}$ & 1.52 & 0.844 & $2.20\mathrm{e}{-5}$ & 2.02 & 0.776 \\
    128 & $1.62\mathrm{e}{-3}$ & 1.03 & 0.996 & $9.53\mathrm{e}{-5}$ & 1.52 & 0.845 & $5.42\mathrm{e}{-6}$ & 2.02 & 0.816 \\
    \bottomrule
  \end{tabular*}
\end{table}

Table~\ref{tab:exp3} yields finest-grid orders $1.03$, $1.52$, and $2.02$ with ratios $\mathcal R_{p,M}\in[0.773,0.996]$, confirming the sharpness of the $\min\{\sigma\nu\alpha,p+1\}$ rate in Theorem~\ref{thm:main_dgp}\textup{(iii)}.

\section{Conclusions}\label{sec:conc}
Under Assumption~\ref{ass:mesh_reg}, the scalar $\mathrm{dG}(p)$ Ritz projection error in $L^\infty(0,T)$ is at most a constant times the best approximation error, with a constant independent of $\lambda$. Applying this estimate to each eigenmode gives an $L^\infty(0,T;X)$ error bound without a logarithmic factor. For the homogeneous problem with $u_0\in D(A^\nu)$, $0<\nu\le1$, the bound gives order $\nu\alpha$ on uniform grids and order $p+1$ on graded grids with $\sigma\ge(p+1)/(\nu\alpha)$, and the numerical results confirm this improvement even when the graded steps are perturbed at random.

Two questions remain open. Is the stability bound uniform as $\alpha$ approaches one? Does $S_{J,p}(0;T^-)$ stay bounded as $J$ increases on grids with geometrically decreasing steps? Further work could address fully discrete $L^\infty((0,T)\times\Omega)$ error estimates and inhomogeneous problems in UMD Banach spaces (cf.\ \cite{AkrivisLarsson2026}).

\section*{Acknowledgments}
The research of Xiaoping Xie was supported by the National Natural Science Foundation of China (12571434). During the preparation of this manuscript, the authors used generative AI tools for language editing and polishing; the authors reviewed and verified all mathematical proofs, numerical results, and references, and take full responsibility for the content of the publication.

\end{document}